\documentclass[pdflatex,sn-mathphys-ay]{sn-jnl}

\usepackage{graphicx}
\usepackage{amsmath,amssymb,amsfonts,bm,mathtools}
\usepackage{amsthm}
\usepackage[title]{appendix}
\usepackage{xcolor}
\hypersetup{hidelinks}
\colorlet{blue}{black}

\usepackage{booktabs}
\usepackage{array,tabularx}
\usepackage{placeins}

\newcommand{\pp}{\bm{p}}
\newcommand{\Ufield}{\boldsymbol{U}}

\theoremstyle{thmstyleone}
\newtheorem{theorem}{Theorem}[section]
\newtheorem{lemma}[theorem]{Lemma}
\newtheorem{proposition}[theorem]{Proposition}

\theoremstyle{thmstyletwo}
\newtheorem{remark}[theorem]{Remark}
\theoremstyle{thmstylethree}

\begin{document}

\title[Multiscale modelling of breast cancer aerotaxis]
{A multiscale phenotype-structured model of breast cancer aerotaxis}

\author*[1]{\fnm{Yu} \sur{Feng}}\email{fengyu@gbu.edu.cn}
\author[2]{\fnm{Shuonan} \sur{Wu}}\email{danielwsn@pku.edu.cn}
\author [2,3,4,5]{\fnm{Lei} \sur{Zhang}}\email{zhangl@math.pku.edu.cn}
\author[6,7]{\fnm{Zhennan} \sur{Zhou}}\email{zhouzhennan@westlake.edu.cn}

\affil*[1]{\orgdiv{Department of Mathematics}, \orgname{Great Bay University},
  \orgaddress{\city{Dongguan}, \country{P.R. China}}}
\affil[2]{\orgdiv{School of Mathematical Sciences}, \orgname{Peking University},
  \orgaddress{\city{Beijing}, \country{P.R. China}}}
\affil[3]{\orgdiv{Beijing International Center for Mathematical Research}, \orgname{Peking University}, \orgaddress{\city{Beijing}, \country{P.R. China}}}
\affil[4]{\orgdiv{Center for Quantitative Biology}, \orgname{Peking University}, \orgaddress{\city{Beijing}, \country{P.R. China}}}
\affil[5]{\orgdiv{Center for Machine Learning Research}, \orgname{Peking University}, \orgaddress{\city{Beijing}, \country{P.R. China}}}
\affil[6]{\orgdiv{Institute for Theoretical Sciences}, \orgname{Westlake University},
  \orgaddress{\city{Hangzhou}, \country{P.R. China}}}
\affil[7]{\orgdiv{Center for Interdisciplinary Studies}, \orgname{Westlake University},
  \orgaddress{\city{Hangzhou}, \country{P.R. China}}}

\abstract{

Breast tumour cells can migrate along oxygen gradients that they help create, while activation of the epidermal growth factor receptor (EGFR) regulates their sensitivity to those gradients. To link this cellular response to population dynamics, we develop a multiscale model in which intracellular states are continuous phenotype coordinates and single-cell dynamics drive transport in phenotype space. The resulting phenotype distribution governs growth, migration, oxygen consumption and ligand exchange. Under fast relaxation, we concentrate this distribution at local intracellular equilibrium and obtain a total-density equation coupled to quasi-steady oxygen and epidermal growth factor (EGF) fields. The reduced model closely reproduces the full model’s radial profiles at short relaxation times. Experimentally motivated simulations with the reduced model show that a density trough and an aggregation peak can form without local proliferation or death. To identify how aerotactic transport can produce this shape, we analyse a travelling front across a prescribed oxygen transition moving at fixed speed. A recursive expansion about a monotone Fisher–KPP front yields a linear problem at each order. We prove that, for sufficiently weak aerotaxis, the series converges and the front remains monotone. At stronger aerotaxis, finite truncations exhibit the trough–peak profile and agree closely with directly computed nonlinear waves.
}


\renewcommand{\pacsbullet}{,\space}

\maketitle

\section{Introduction}
\label{sec:introduction}

In confinement experiments, mammary epithelial cells and primary
breast-tumour cells migrate towards higher oxygen concentrations, a
response known as aerotaxis \cite{deygas2018redox,mikaelian2022egfr}.
Blocking activation of the epidermal growth factor receptor (EGFR)
suppresses this migration in the primary breast-tumour populations
tested \cite{mikaelian2022egfr}. An oxygen gradient thus provides a
directional cue, but how strongly cells respond also depends on their
intracellular state. As cells move, they change where oxygen is consumed
and can thereby reshape the gradient. Because oxygen affects both
growth and movement, changes in local cell density can result from
proliferation and death as well as from redistribution. We ask how
intracellular regulation and oxygen feedback shape the density profile,
and which features of that profile can arise from directed
redistribution without local growth.

Nutrient-coupled tumour models provide a starting point for describing
how cells modify and respond to their environment
\cite{greenspan1972models}. Continuum and free-boundary models connect
these interactions to pressure-driven motion, boundary stability and
travelling-wave geometry
\cite{perthame2014heleshaw,liu2019nutrient,feng2023boundary,feng2025nonsymmetric}.
In an ecological model of the tumour microenvironment,
\citet{wang2025siap} used solution landscape analysis to show how
tumour-cell migration can promote entry into dormancy and how migration
of tumour-supporting cells can facilitate subsequent immune escape.
For aerotaxis, we also need to distinguish how cells in different states
respond to the same cue. For example, two regions with the same total
cell density and oxygen gradient can have different aerotactic fluxes
if their cells differ in receptor activation. The same issue arises
when oxygen consumption varies with cell state: knowing how many cells
are present does not tell us how much oxygen they collectively consume.

We therefore describe the population by the distribution of
intracellular states at each spatial position. The quantities of
interest vary continuously as cells respond to their surroundings.
Using them as phenotype coordinates allows us to follow changes in a
cell's state and relate those changes to its contribution to population
movement, growth and environmental exchange. Related work has
represented cell-state variation through discrete populations
\cite{dou2023autophagy}, continuous metabolic traits under heterogeneous
oxygen supply \cite{lorenzi2018role,villa2021modeling}, and data-informed
descriptions of tumour heterogeneity \cite{li2026mathematical}.
Individual-based models have also linked intracellular signalling to
collective migration \cite{vitallopez2011modeling}, and individual-level
rules have been used to derive continuous phenotype-structured
equations \cite{lorenzi2025phenotype}. In a
trait-structured chemotaxis model, \citet{freingruber2025trait} link
receptor occupancy to movement and proliferation and analyse the
monotonicity of the resulting waves. In our setting, the directional
cue and the signal regulating sensitivity are distinct: the oxygen
gradient directs migration, while epidermal growth factor (EGF)
modulates the strength of the response through EGFR activation.

To represent this coupling, we use levels of hypoxia-inducible factor
(HIF) and activated EGFR as phenotype coordinates. Single-cell
regulatory dynamics determine how cells move through phenotype space,
while the local distribution of states governs population growth,
aerotactic flux, oxygen consumption and EGF exchange. The population
thus modifies the same oxygen and EGF fields that regulate its
intracellular dynamics.

Resolving intracellular state in addition to position makes the full
model costly to simulate. A fast-relaxation reduction yields a model
for total cell density coupled to quasi-steady oxygen and EGF fields.
The reduction retains state-dependent regulation through local
equilibrium phenotypes without tracking the full phenotype
distribution. At short relaxation times, the full and reduced models
give closely matching radial profiles. We then use the reduced model
to distinguish redistribution from local growth. In experimentally
motivated simulations, a density trough and an aggregation peak still
form when local proliferation and death are removed but aerotaxis is
retained.

This finding raises a more specific question: how can movement towards
higher oxygen deplete cells in one region while concentrating them in
another? Non-monotone fronts and aggregation have been studied in
models of cell invasion and chemotaxis
\cite{landman2008tactically,calvez2018traveling}. In bacterial range
expansion, the interplay of growth, chemotaxis and diffusion can produce
related patterns \cite{cremer2019chemotaxis}, and trough--peak profiles
have been characterised analytically \cite{narla2021traveling}.
Collective aerotactic patterns have also been studied in oxygen-coupled
models \cite{cochetescartin2021hypoxia}. Here we focus on how a monotone
density front changes shape as aerotaxis strengthens.

To isolate a transport mechanism that can account for the trough and
peak observed in the radial simulations, we study a one-dimensional
front across a prescribed oxygen transition moving at fixed speed.
A recursive expansion about the Fisher--KPP front without aerotaxis
reduces the deformation problem to a sequence of linear problems.
Under a decay condition on the drift, we prove that the series
converges to a travelling front for small aerotactic strengths at each
fixed speed above the Fisher--KPP minimum. At the speed for which the
Fisher--KPP profile is explicit, finite truncations using the same
coefficient profiles closely match directly computed nonlinear waves
on both sides of the onset of non-monotonicity and capture the trough
and peak even at the largest aerotactic strength tested. The front
analysis identifies a mechanism for this shape: although the drift
points towards higher oxygen throughout, its rise and fall across the
oxygen transition contribute to local dilution and compression,
respectively. Together with diffusion and growth, these effects
explain how movement in the same direction can deplete one region
while concentrating cells in another.

Section 2 presents the phenotype-structured model and its
fast-relaxation reduction. Section 3 compares the full and reduced
models and uses the reduced model to examine redistribution in
experimentally motivated simulations. Section 4 analyses how
aerotaxis changes travelling-front profiles, and the final section
discusses the findings and future directions.

\section{A multiscale model of phenotype-regulated aerotaxis}
\label{sec:Model derivations}

An oxygen gradient provides a directional cue, but the response of a
cell also depends on its intracellular state. In particular, EGFR
activation regulates the aerotactic response of breast tumour cells
\cite{mikaelian2022egfr}. Cells with different signalling histories can
therefore have different responses to the same local environment.
At the population scale, their movement changes the spatial distribution
of cells, while oxygen consumption and EGF secretion and uptake modify
the environment that regulates them. Explaining population-level
aerotaxis thus requires a description of both how individual cells
respond to their surroundings and how their collective activity changes
those surroundings.

\begin{figure}[t]
  \centering
  \includegraphics[width=\textwidth]{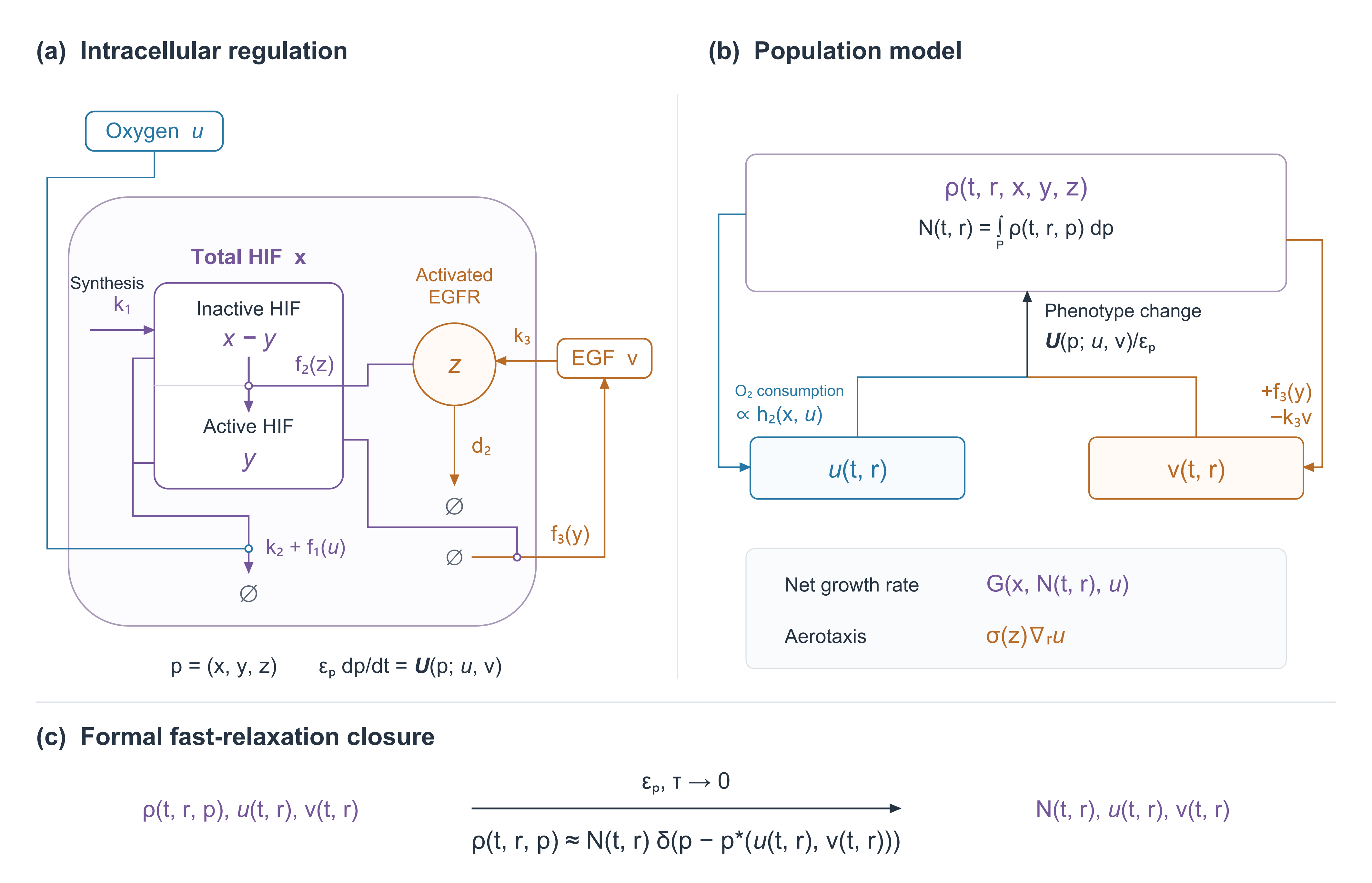}
  \caption{Multiscale structure of the phenotype-regulated
  aerotaxis model. (a) Intracellular HIF--EGFR regulation, with total HIF
  $x$, active HIF $y$ and activated EGFR $z$. Arrowheads show production,
  conversion or loss; open-circle endpoints show regulation. Labels
  $f_2(z)$, $k_2+f_1(u)$, $d_2$ and $k_3$ are rate coefficients;
  $k_1$ and $f_3(y)$ are production or secretion rates. Active HIF
  regulates EGF secretion without being consumed. (b) Phenotype
  transport and environmental feedback for the population density
  $\rho$. Signed EGF labels distinguish per-cell secretion and uptake
  before conversion factors; oxygen consumption is proportional to
  $h_2(x,u)$. The phenotype velocity is $\Ufield/\varepsilon_p$.
  The lower strip shows the additional growth and movement laws.
  (c) Formal fast-relaxation closure through the local equilibrium
  phenotype and quasi-steady oxygen and EGF.}
  \label{fig:chem}
\end{figure}

We retain this connection by describing the population over both
position and intracellular state. The intracellular equations determine
how a cell changes state along its trajectory. The distribution of these
states then determines the local growth, migration and environmental
exchange rates: cell number alone does not specify these rates when
the population contains different phenotypes. Summing the per-cell
contributions supplies the feedback to oxygen and EGF. Figure~\ref{fig:chem}
shows the intracellular mechanism, its population-level coupling and
the equilibrium approximation used when cellular states and environmental
fields relax rapidly.

\suppressfloats[t]

\subsection{Intracellular regulation and phenotype dynamics}
\label{sec:The dynamics of a single cell}

We first describe the response of one cell to the oxygen and extracellular
EGF concentrations at its location, denoted by \(u,v\geq0\).
The intracellular variables are
\[
 \begin{aligned}
 x&:\ \text{effective total HIF abundance},\\
 y&:\ \text{transcriptionally active HIF abundance},\\
 z&:\ \text{effective abundance of activated EGFR}.
 \end{aligned}
\]
We write \(\pp=(x,y,z)\). Since active HIF is part of the total pool,
the inactive HIF abundance is \(H=x-y\), and admissible states satisfy
\(0\leq y\leq x\) and \(z\geq0\). Thus the phenotype domain is
\begin{equation}
 \mathcal P:=\bigl\{(x,y,z)\in[0,\infty)^3:0\leq y\leq x\bigr\}.
 \label{eq:single-cell-admissible-set}
\end{equation}

Time \(t\) is measured on the population scale. The balances below
follow Figure~\ref{fig:chem}(a), with intrinsic reaction terms
\(U_1,U_2,U_3\) for \(x,y,z\), respectively. Their conversion to
rates of state change introduces the factor \(1/\varepsilon_p\),
where \(\varepsilon_p>0\) is the intracellular-to-population
relaxation time ratio.

\paragraph{HIF synthesis and degradation.}
Following \citet{ferrante2023modelling}, we assume that HIF is synthesized
at a constant rate \(k_1>0\). It is degraded through an
oxygen-independent pathway, with coefficient \(k_2>0\), and a
PHD-mediated oxygen-dependent pathway, with nondecreasing coefficient
\(f_1(u)\).
We treat PHD abundance as constant and assume the same degradation
coefficient for inactive and active HIF. The total-HIF balance is
therefore synthesis minus loss from the whole pool:
\begin{equation}
 U_1=k_1-\bigl(k_2+f_1(u)\bigr)x.
 \label{eq:intracellular-total-hif-rate}
\end{equation}
\paragraph{HIF activation.}
EGFR signalling can enhance HIF expression and transcriptional effects
\cite{peng2006crosstalk}. We represent this interaction by an effective
conversion of inactive to active HIF, with coefficient \(f_2(z)\).
The amount available for activation is \(x-y\), so the production
rate of active HIF is \(f_2(z)(x-y)\). Subtracting its degradation gives
\begin{equation}
 U_2=f_2(z)(x-y)-\bigl(k_2+f_1(u)\bigr)y.
 \label{eq:intracellular-active-hif-rate}
\end{equation}
Conversion decreases inactive HIF by the same amount that it increases
active HIF. It therefore changes \(y\) without changing total HIF
\(x\), which explains the absence of an activation term in
\eqref{eq:intracellular-total-hif-rate}.

\paragraph{EGFR activation.}
Extracellular EGF binds to its receptor and promotes EGFR activation
\cite{mikaelian2022egfr}. We assume that receptor recycling maintains
an approximately constant amount of available receptor. Its abundance
is absorbed into a coefficient \(k_3>0\), giving the effective
activation term \(k_3v\).

Deactivation, internalization and degradation
are represented by the first-order loss \(d_2z\), with \(d_2>0\).
Thus
\begin{equation}
 U_3=k_3v-d_2z.
 \label{eq:intracellular-egfr-rate}
\end{equation}

Together these reaction terms define the intracellular vector field
\(\Ufield=(U_1,U_2,U_3)^{\mathsf T}\).

On the population time scale,
the state of a cell satisfies
\begin{equation}
 \varepsilon_p\frac{d\pp}{dt}=\Ufield(\pp;u,v).
 \label{eqn:celldynamics-model}
\end{equation}
Small \(\varepsilon_p\) means rapid intracellular adjustment relative
to population evolution. The inputs \(u,v\) in this equation are the
concentrations experienced along the cell's trajectory, so they can
change with its position and with the surrounding population.

\paragraph{Exchange with extracellular EGF.}
The cell also changes its environment. We assume that active HIF
regulates the per-cell EGF secretion rate, denoted by \(f_3(y)\),
with available secretion substrate absorbed into this effective law.
This link is motivated by hypoxia-regulated tumour-secreted factors
\cite{singh2019targeting} and the role of EGF--EGFR signalling in
aerotaxis \cite{mikaelian2022egfr}. It is a modelling hypothesis and
does not assert that EGF is a direct HIF target. Binding to EGFR also
removes extracellular EGF at per-cell rate \(k_3v\), before conversion
to concentration units. These secretion and uptake rates provide the
cell's contributions to the EGF equation at the population scale.

For \(i=1,2,3\), we assume that \(f_i:[0,\infty)\to[0,\infty)\)
is bounded, nondecreasing and \(C^1\), with \(f_i(0)=0\).
In particular, \(f_2(0)=0\) excludes EGFR-independent HIF activation
from this model.

\label{sec:single-cell-equilibrium}
\paragraph{Equilibrium in a fixed environment.}
To identify the state approached under sustained environmental inputs,
we now hold \(u,v\) fixed. Setting the three reaction rates in
\eqref{eq:intracellular-total-hif-rate}--\eqref{eq:intracellular-egfr-rate} to zero
gives the unique equilibrium
\(\pp^*(u,v)=(x^*(u),y^*(u,v),z^*(v))\):
\begin{equation}
 \begin{aligned}
 x^*(u)&=\frac{k_1}{k_2+f_1(u)}\leq k^*:=\frac{k_1}{k_2},\qquad
 z^*(v)=\frac{k_3v}{d_2},\\
 y^*(u,v)&=\frac{f_2(z^*(v))}
 {f_2(z^*(v))+k_2+f_1(u)}\,x^*(u)<x^*(u).
 \end{aligned}
 \label{eqn:intracellular-equilibrium}
\end{equation}

\begin{proposition}
\label{prop:single-cell-stability}
For every fixed \(u,v\geq0\) and \(\varepsilon_p>0\), the domain
\(\mathcal P\) is forward invariant under
\eqref{eqn:celldynamics-model}, and the equilibrium
\eqref{eqn:intracellular-equilibrium} is globally asymptotically stable
in \(\mathcal P\).
\end{proposition}

The proof is given in Appendix~\ref{app:intracellular-stability}.
Forward invariance also holds for nonnegative time-dependent inputs.
Furthermore, if \(x\leq k^*\) initially, this bound is preserved since
the first component of \(\Ufield\) is nonpositive at \(x=k^*\).
The equilibrium result identifies the local phenotype used in the
reduction.

\subsection{The phenotype-structured population and environmental feedback}
\label{sec:The macroscopic model}
\label{sec: The density model}

Let \(r\in\mathbb R^{\mathrm{dim}}\), with
\(\mathrm{dim}\in\{1,2,3\}\), denote spatial position. We describe
the population by \(\rho(t,r,\pp)\geq0\), its density with respect
to position and phenotype. At a given location, cells can occupy
different intracellular states, reflecting their previous environments
and ongoing adjustment. Integrating over these states gives the total
local cell density:
\begin{equation}
 N(t,r)=\int_{\mathcal P}\rho(t,r,\pp)\,d\pp.
 \label{eqn: total N}
\end{equation}
We assume that the initial population is supported in \(x\leq k^*\).

\paragraph{Changes in phenotype.}
For prescribed fields \(u(t,r),v(t,r)\), equation
\eqref{eqn:celldynamics-model}, evaluated at each cell's current
position, determines the phenotype velocity \(\Ufield/\varepsilon_p\).
As cells change state, the population moves between regions of phenotype
space. This redistributes cells without changing their number, so
conservation gives the phenotype-transport contribution
\(-\varepsilon_p^{-1}\nabla_{\pp}\cdot(\rho \Ufield)\).
We prescribe a zero density trace on the inflow
boundary, where \(\Ufield\cdot\boldsymbol{\nu}<0\) for the outward normal
\(\boldsymbol{\nu}\), and require the phenotype flux to vanish at
infinity.
An auxiliary scattering construction leading to this transport law is
given in Appendix~\ref{sec: Derivation of the macroscopic density model}.

\paragraph{Cell movement.}
To connect intracellular state to spatial redistribution, we add the
movement laws shown in the lower strip of Figure~\ref{fig:chem}(b).
Random movement is represented by diffusion with constant coefficient
\(\alpha_1>0\). For directed movement, the oxygen gradient supplies
the direction, while activated EGFR determines the response strength.
We therefore choose the aerotactic velocity \(\sigma(z)\nabla_r u\),
where \(\sigma\) is continuous, bounded and nondecreasing, with
\(\sigma(0)=0\). Thus cells without activated EGFR have no aerotactic
drift, and greater activation can increase sensitivity to the same
oxygen gradient \cite{mikaelian2022egfr}.

The corresponding cell flux is \(\sigma(z)\rho\nabla_r u\), and its negative divergence gives the contribution of aerotaxis to the local density balance. HIF influences this flux indirectly through oxygen consumption and EGF secretion, which shape the oxygen gradient and modulate EGFR activation, respectively.

\paragraph{Growth and death.}
We assume that daughter cells inherit the parental phenotype. Division
therefore increases the density at the parent's phenotype. We separate
anaerobic and aerobic contributions to division, denoted by \(h_1(x)\)
and \(h_2(x,u)\), and represent crowding-related death by the per-cell
loss \(\kappa N\). The resulting net growth rate per cell is
\begin{equation}
 G(x,N,u)=h_1(x)+h_2(x,u)-\kappa N,\qquad \kappa>0.
 \label{eqn:Growth_fcn}
\end{equation}
The oxygen dependence of the equilibrium HIF level motivates using
\(x/k^*\) as a coordinate for metabolic adaptation. We prescribe an
anaerobic contribution that increases from zero at \(x=0\) to a
maximum \(\varphi>0\) at \(x=k^*\). The aerobic contribution
instead decreases from its oxygen-dependent maximum \(\bar h(u)\)
at \(x=0\) to zero at \(x=k^*\). Adapting the division-rate laws
in \cite{lorenzi2018role}, we choose
\begin{equation}
 \begin{aligned}
 h_1(x)&=\varphi\left[1-\left(1-\frac{x}{k^*}\right)^2\right],\qquad
 h_2(x,u)=\bar h(u)\left[1-\left(\frac{x}{k^*}\right)^2\right].
 \end{aligned}
 \label{eqn:2consumptions}
\end{equation}
The quadratic factors provide smooth interpolations between these
limits. We assume that \(\bar h\) is
nonnegative and Lipschitz continuous, with \(\bar h(0)=0\), so aerobic
division also vanishes in the absence of oxygen. Both division rates
are nonnegative on \(0\leq x\leq k^*\). Intracellular invariance,
phenotype inheritance and phenotype-preserving movement maintain this
support condition.

\label{sec:extracellular-environment}
\paragraph{Environmental exchange.}
The environmental equations sum the activity of cells in all phenotypic
states at each location. For oxygen, we assume that consumption is
proportional to the aerobic division rate \(h_2(x,u)\). Multiplying
this per-cell rate by \(\rho\) and integrating over \(\mathcal P\)
gives total local consumption, with conversion factor \(\eta_1>0\).
Consequently, populations with the same total density can consume
oxygen at different rates if their HIF distributions differ.

For EGF secretion, a small phenotype element \(d\pp\) contributes
cell density \(\rho(t,r,\pp)\,d\pp\). Each of these cells secretes
at rate \(f_3(y)\), so summing their contributions gives the local
EGF production term
\[
 \eta_2\int_{\mathcal P}f_3(y)\rho(t,r,\pp)\,d\pp,
\]
where \(\eta_2>0\) converts secretion into extracellular concentration
change. The same construction gives oxygen consumption. For
receptor-mediated uptake, the per-cell rate \(k_3v\) is independent
of phenotype, so
\[
 \int_{\mathcal P}k_3v\rho\,d\pp=k_3vN.
\]
Multiplication by
the conversion factor \(\eta_3>0\) gives the extracellular EGF loss.

Oxygen and EGF also diffuse, with coefficients \(\alpha_2,\alpha_3>0\),
and undergo background loss, with coefficients \(\xi_1,d_1>0\).
A prescribed nonnegative source \(q(t,r)\) represents oxygen supplied
within the spatial domain, for example by blood vessels
\cite{li2026mathematical}.

\paragraph{The coupled system.}
Let \(\tau>0\) be the common environmental-to-population relaxation
time ratio for the two fields. Combining conservation, movement, growth
and environmental exchange gives the full system
\begin{subequations}
\label{eqn: density model}
\begin{align}
 \partial_t\rho
 &= -\frac{1}{\varepsilon_p}\nabla_{\pp}\cdot(\rho \Ufield)
    +\alpha_1\Delta_r\rho
    -\nabla_r\cdot\bigl(\sigma(z)\rho\nabla_r u\bigr)
    +G(x,N,u)\rho,
 \label{eqn:macrodensity}\\
 \tau\partial_tu
 &=\alpha_2\Delta_ru
   -\eta_1\int_{\mathcal P}h_2(x,u)\rho\,d\pp
   -\xi_1u+q(t,r),
 \label{eqn:tau-u}\\
 \tau\partial_tv
 &=\alpha_3\Delta_rv
   +\eta_2\int_{\mathcal P}f_3(y)\rho\,d\pp
   -\eta_3k_3Nv-d_1v.
 \label{eqn:tau-v}
\end{align}
\end{subequations}
The environment changes intracellular states and population behaviour,
while consumption, secretion and uptake change the environment.
The intracellular field is inherited from the single-cell balances;
the growth, movement and exchange laws specify how cellular state
affects the population and its surroundings. Spatial geometry, boundary
conditions and numerical parameter choices are specified in
Section~\ref{sec:numerical-results}.

\subsection{Fast-relaxation reduction}
\label{sec:Model reduction}

The full system resolves three phenotype coordinates in addition to
space. We seek a reduced description in terms of \(N,u,v\) when
intracellular and environmental relaxation are fast relative to
population evolution. These are independent assumptions, measured by
\(\varepsilon_p\ll1\) and \(\tau\ll1\), respectively.

\paragraph{Total-density balance.}
Before making any relaxation approximation, we
integrate \eqref{eqn:macrodensity} over \(\mathcal P\). The
phenotype-transport term contributes only a boundary integral, which
vanishes under the conditions in Section~\ref{sec:The macroscopic model}.
This leaves the balance
\begin{equation}
 \begin{aligned}
 \partial_tN
 &=\alpha_1\Delta_rN
   -\nabla_r\cdot\left[
     \left(\int_{\mathcal P}\sigma(z)\rho\,d\pp\right)\nabla_ru
     \right]
   +\int_{\mathcal P}G(x,N,u)\rho\,d\pp.
 \end{aligned}
 \label{eq:exact-total-density-balance}
\end{equation}
Although the phenotype coordinates have been integrated
out, the weighted growth and aerotactic terms still depend on the
distribution \(\rho\), not only on its total density \(N\). A closure
approximation is therefore needed.

\paragraph{Intracellular relaxation.}
For fixed local inputs, Proposition~\ref{prop:single-cell-stability}
identifies the attracting phenotype \(\pp^*(u,v)\) in
\eqref{eqn:intracellular-equilibrium}. Assuming fast relaxation and
initial distributions concentrated near this equilibrium, we use the
formal closure
\begin{equation}
 \rho(t,r,\pp)\approx N(t,r)\,
 \delta\bigl(\pp-\pp^*(u(t,r),v(t,r))\bigr).
 \label{eqn: ansatz_rho}
\end{equation}
The Dirac mass retains the total cell density at each position while
replacing the distribution of intracellular states by one local
equilibrium. It neglects phenotype spread and finite adjustment to
changes in the environment. For a continuous per-cell response \(a\)
for which the integral is defined, this approximation gives
\begin{equation}
 \int_{\mathcal P}a(\pp;u,v)\rho(t,r,\pp)\,d\pp
 \approx a(\pp^*(u,v);u,v)\,N(t,r).
 \label{eq:equilibrium-moment-closure}
\end{equation}
For example, taking \(a(\pp;u,v)=\sigma(z)\) replaces
\(\int_{\mathcal P}\sigma(z)\rho\,d\pp\) by
\(\sigma(z^*)N\): the local aerotactic flux is evaluated using the
equilibrium receptor activation instead of the full phenotype
distribution. Growth, oxygen consumption and EGF secretion are closed
by the same rule.

\paragraph{Quasi-steady environment.}
The second approximation treats oxygen and EGF as having adjusted to
the current population. For \(\tau\ll1\), we neglect their time
derivatives, removing the environmental transients while retaining
spatial diffusion and cellular exchange. Together with the intracellular
closure, this gives
\begin{subequations}
\label{eqn: reduced density model}
\begin{align}
 \partial_tN
 &=\alpha_1\Delta_rN+G(x^*,N,u)N
   -\nabla_r\cdot\bigl(\sigma(z^*)N\nabla_ru\bigr),\\*
 0&=\alpha_2\Delta_ru-\eta_1h_2(x^*,u)N-\xi_1u+q(t,r),\\*
 0&=\alpha_3\Delta_rv+\eta_2f_3(y^*)N-\eta_3k_3Nv-d_1v,
\end{align}
\end{subequations}
where \((x^*,y^*,z^*)=\pp^*(u(t,r),v(t,r))\) is the local equilibrium
defined in \eqref{eqn:intracellular-equilibrium}.
These phenotypes vary with the local environment; no separate
phenotype evolution equation is solved.

The intracellular equilibrium gives the phenotype
for given \(u,v\). We complete the quasi-steady closure by following
an environmental equilibrium branch as the density evolves.
Under homogeneous no-flux EGF conditions, \(v\equiv0\) is always
a quasi-steady solution and positive solutions may coexist.
Appendix~\ref{app:egf-branches} describes how we
initialize and continue the EGF branch.
Section~\ref{sec:Comparison of the phenotype model and its reduced model}
assesses the approximation by comparing the full and reduced models
on the selected branch.

\section{Numerical assessment and mechanisms of radial redistribution}
\label{sec:numerical-results}
The model connects intracellular state to population movement through
two coupled processes: cells modify their oxygen environment, and their
signalling state regulates the response to the resulting gradient.
We first assess whether the reduced system retains the population
profiles of the phenotype-structured model. We then use the reduced
system to distinguish the roles of local population growth, oxygen
consumption and EGFR-dependent responsiveness in the formation of a
trough--peak density profile.

\subsection{Radial setting and parameter choices}
\label{sec:Settings of the phenotype model and its reduced model}
We consider radially symmetric solutions on a two-dimensional disk of
radius \(R=10\). The radial coordinate is \(r\in[0,R]\), with
\(\Delta_r w=r^{-1}\partial_r(r\partial_r w)\). We set \(q=0\), so
oxygen enters only through the outer boundary. Radial symmetry at the
centre and the outer boundary conditions give
\begin{equation}
\label{eq:numerical-radial-boundaries}
\begin{aligned}
 \partial_r\rho=\partial_r N=\partial_r u=\partial_r v&=0,
       &&r=0,\\
 \partial_r\rho=\partial_r N=\partial_r v&=0,\qquad u=u_B=10,
       &&r=R.
\end{aligned}
\end{equation}
The conditions on \(\rho\) and \(N\) apply to the full and reduced
models, respectively. At \(r=R\), cell diffusion has zero flux, while
outward aerotactic transport is retained and no cells enter the domain.
Thus the cell boundary conditions do not impose zero total flux.

The initial cell cluster has a nearly uniform interior and a smooth edge:
\begin{equation}
\label{eq:numerical-initial-density}
 N_0(r)=\frac{N_{\mathrm c}}{2}
 \left[1-\tanh\left(\frac{r-r_0}{w_0}\right)\right],
 \qquad N_{\mathrm c}=\frac8{15},\quad r_0=5,\quad w_0=0.2.
\end{equation}
For the model comparison, both systems start from this total density
and the same environmental fields \(u_0,v_0\). These fields solve the
quasi-steady environmental equations in
\eqref{eqn: reduced density model} with \(N=N_0\), using the Newton
initial guesses \(u=u_B\) and \(v=5\); the selected EGF solution is
positive for the reference parameters. The full-model phenotype
distribution is initialized by Gaussian weights centred at the local
equilibrium \eqref{eqn:intracellular-equilibrium}, with width parameters
\(\sqrt{\varepsilon_p}(1,1,5)\), truncated to
\(y\leq x\) and normalized at each radius to have marginal \(N_0\).
The initialization and discretization are detailed in
Appendix~\ref{app:numerical discretization}.

We use Hill response functions,
\begin{equation}
\label{eq:numerical-response-functions}
\begin{aligned}
 f_i(s)&=\bar f_i\frac{s^{n_i}}{s^{n_i}+M_i^{n_i}},
       &&s\geq0,\quad i=1,2,3,\\
 \bar h(u)&=\bar h_{\max}
       \frac{u^{n_{\bar h}}}{u^{n_{\bar h}}+M_{\bar h}^{n_{\bar h}}},
       &&u\geq0,\\
 \sigma(z)&=\bar\sigma
       \frac{z^{n_\sigma}}{z^{n_\sigma}+M_\sigma^{n_\sigma}},
       &&z\geq0.
\end{aligned}
\end{equation}
The prefactors set the maximum responses, the \(M\)'s are half-maximum
input levels, and the exponents control the steepness of each response.
Table~\ref{table:Biological parameters} gives the reference values.
Time, space, cell density and molecular levels are expressed in relative
units. The parameters are chosen for qualitative exploration, with
reference to \cite{ferrante2023modelling,lorenzi2018role}; they have not
been fitted to a particular experiment.

\begin{table}[htbp]
\footnotesize
\caption{Model parameters and reference numerical values for the
response functions in \eqref{eq:numerical-response-functions}.
For the full--reduced comparison,
\(\varepsilon_p=\tau=\lambda\in\{1,0.2,0.05,0.01,0.001\}\).
The parameter changes for the mechanism tests are specified in
Section~\ref{sec:experiments}.}
\label{table:Biological parameters}
  \begin{tabularx}{0.95\textwidth}{|c|>{\raggedright\arraybackslash}X|>{\raggedright\arraybackslash}p{0.25\textwidth}|} \hline
   Symbol & Meaning & Reference value \\ \hline
    $R$  & Radius of the computational domain & 10 \\
    $k_1$  & HIF synthesis rate & 5 \\
    $k_2$  & Oxygen-independent HIF degradation rate constant & 1  \\ 
    $k_3$  & Effective EGFR activation coefficient & 1\\
    $f_1(u)$  & Oxygen-dependent HIF degradation coefficient & $\bar{f}_1=25$, $M_1=5$, $n_1=2$ \\ 
    $f_2(z)$  & EGFR-dependent HIF activation coefficient & $\bar{f}_2=4$, $M_2=4$, $n_2=2$ \\ 
    $f_3(y)$  & EGF secretion rate per cell & $\bar{f}_3=8$, $M_3=2$, $n_3=2$ \\ 
    $d_1$  & Extracellular EGF degradation rate constant & 1\\ 
    $d_2$  & Effective activated-EGFR loss rate constant & 0.2\\ 
    $\varphi$  & Maximal anaerobic division rate & 0.8\\ 
    $\bar{h}(u)$  & Oxygen-dependent factor in the aerobic division rate & $\bar{h}_{\text{max}}=3$, $M_{\bar{h}}=5$, $n_{\bar{h}}=2$ \\ 
    $\varepsilon_p$ & Intracellular-to-population time-scale ratio & $\lambda$ \\
    $\tau$ & Environmental-to-population time-scale ratio & $\lambda$ \\
    $\xi_1$ & Background oxygen loss rate constant & 0.25\\ 
    $\alpha_1$ & Random cell-movement diffusion coefficient & 0.0015\\ 
    $\alpha_2$ & Oxygen diffusion coefficient & 1\\ 
    $\alpha_3$  & EGF diffusion coefficient & 1\\ 
    $\eta_1$ & Conversion factor from aerobic division to oxygen consumption & 4\\ 
    $\eta_2$  & Conversion factor for EGF secretion & 2\\ 
    $\eta_3$  & Conversion factor from receptor binding to EGF uptake & 1\\ 
    $q(t,r)$ & Oxygen source within the spatial domain & $0$\\ 
    $\sigma(z)$ & EGFR-dependent aerotactic sensitivity & $\bar{\sigma}=0.75$, $M_{\sigma}=6$ , $n_{\sigma}=8$ \\  
    $u_B$ & Prescribed boundary oxygen concentration & 10 \\
    $\kappa$ & Coefficient of density-dependent cell death & 1.5 \\ 
    \hline
  \end{tabularx}
\end{table}

\subsection{Assessment of the fast-relaxation approximation}
\label{sec:Comparison of the phenotype model and its reduced model}
\begin{figure}[htbp]
  \centering
  \includegraphics[width=0.96\textwidth]{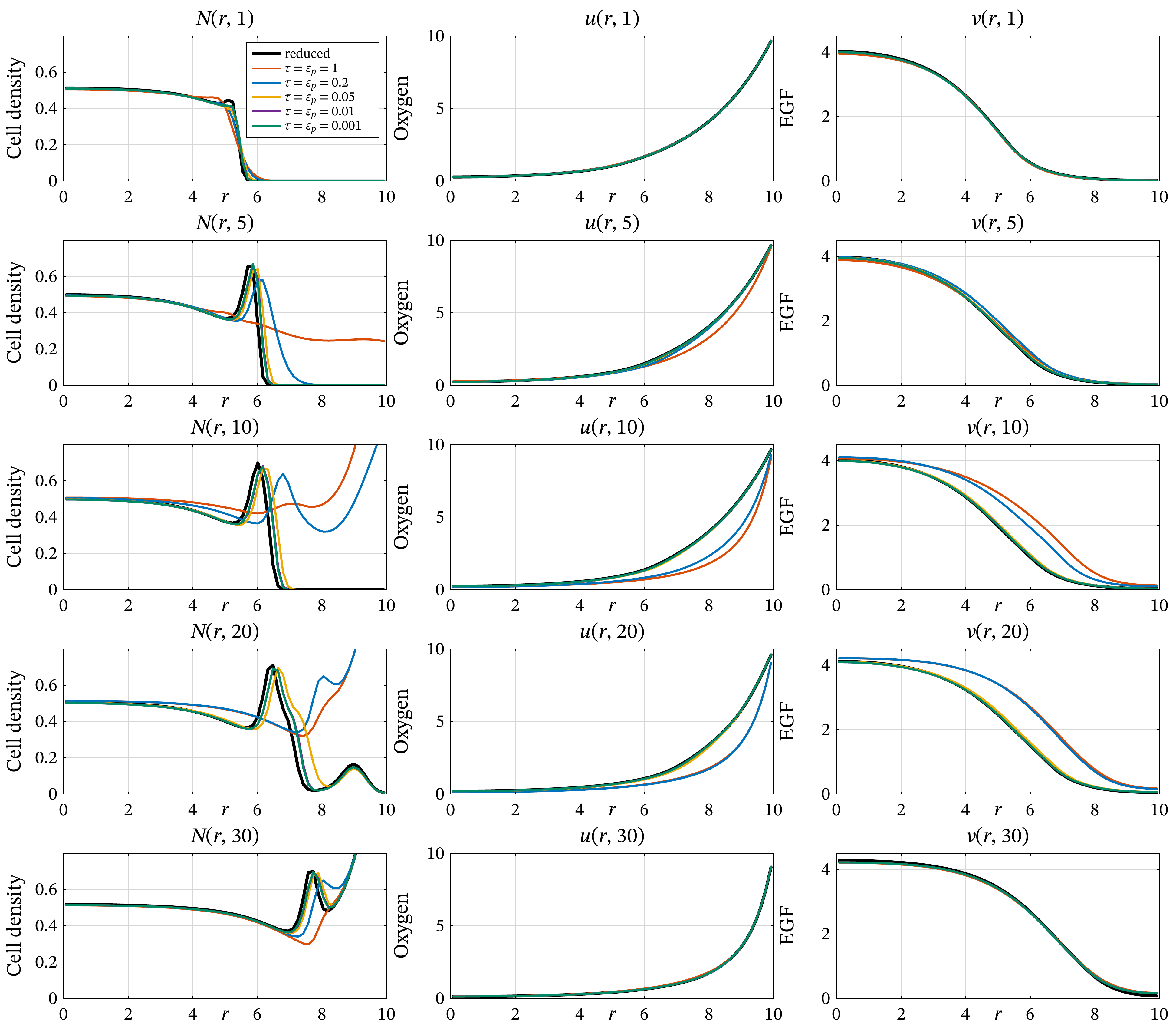}
  \caption{Full and reduced radial profiles with matched initial total
  density and environmental fields. Columns show cell density \(N\),
  oxygen \(u\) and EGF \(v\); rows correspond to
  \(t=1,5,10,20,30\). Black curves show the reduced model; coloured
  curves show the full model for
  \(\tau=\varepsilon_p=\lambda\in\{1,0.2,0.05,0.01,0.001\}\).
  All other parameters are fixed at their reference values.
  The full-model curves use the truncated initial weights
  in \eqref{eq:app-comparison-initial-rho}. The density panels show
  \(0\leq N\leq0.8\) to resolve the interior front.}
  \label{fig:full-reduced-profiles}
\end{figure}

We compare the profiles of \(N,u,v\) from
\eqref{eqn: density model} and \eqref{eqn: reduced density model}
at the same radial cell centres, starting from matched total density
and environmental fields. We decrease \(\tau=\varepsilon_p=\lambda\),
which also reduces the initial phenotype width prescribed for the full
model in Section~\ref{sec:Settings of the phenotype model and its reduced model};
the remaining parameters are held fixed.
Figure~\ref{fig:full-reduced-profiles} shows the profiles at
\(t=1,5,10,20,30\) for
\(\lambda\in\{1,0.2,0.05,0.01,0.001\}\).

At the two largest values of \(\lambda\), the full and
reduced models give fronts that differ in position and shape.
At \(t=5\), for example, the \(\lambda=1\) profile lacks the
pronounced internal peak of the reduced solution and has a broader
outer tail. Oxygen and EGF also differ appreciably. At
\(\lambda=0.01\) and \(0.001\), both models give closely matching
oxygen and EGF profiles and exhibit the same trough--peak density
pattern as the front develops. The remaining density differences are
most visible near the moving front and its peak.

The recovery of this density pattern supports using the
reduced model to investigate how the trough and peak form.
Appendix~\ref{app:numerical discretization} describes the numerical scheme, including how the constraint \(y\leq x\) is treated on the Cartesian phenotype grid.

\subsection{Experimentally motivated mechanism tests}
\label{sec:experiments}
Outward cluster expansion can reflect cell division, directed movement,
or both. Confinement experiments help distinguish these processes:
proliferation inhibition preserves oxygen-directed migration in
MCF10A mammary epithelial cells \cite{deygas2018redox}, whereas
respiratory and EGFR inhibition suppress aerotaxis in the tested
primary breast-tumour cells \cite{mikaelian2022egfr}. Guided by these
observations, we ask three corresponding questions in the reduced model.
The interventions are idealized changes to model processes, with
continuous parameter sweeps exploring responses between their endpoints.

All tests use \eqref{eq:numerical-initial-density}, the domain and
boundary conditions above, and final time \(T=5\). The common parameters
are those in Table~\ref{table:Biological parameters}, except for
\begin{equation}
 \xi_1=0.0757,\qquad \eta_2=1.2,\qquad M_3=0.45,\qquad
 \bar\sigma=1.15,\qquad n_\sigma=1.
 \label{eq:mechanism-reference-parameters}
\end{equation}
The environmental fields are solved for the relevant intervention using
the initialization and branch-selection procedure in
Appendix~\ref{sec:Discretization of the reduced model}.
Table~\ref{tab:mechanism-tests} summarizes the changes. 

\begin{table}[htbp]
\small
\caption{Processes varied in the reduced-model mechanism tests.
All unlisted rates and response laws are retained.}
\label{tab:mechanism-tests}
\begin{tabularx}{\textwidth}{@{}>{\raggedright\arraybackslash}p{0.23\textwidth}>{\raggedright\arraybackslash}X >{\raggedright\arraybackslash}p{0.27\textwidth}@{}}
\hline
Question & Model intervention & Values compared \\ \hline
Is local growth needed? & Scale the complete local reaction by
\(\vartheta_{\rm p}\) and aerotactic flux by \(\vartheta_{\rm a}\).
& \((\vartheta_{\rm p},\vartheta_{\rm a})=(1,1),(0,1),(0,0)\) \\
How does respiration affect redistribution? & Replace \(h_2\) by
\(\theta h_2\) in aerobic division and oxygen consumption.
& \(\theta=0,0.1,0.25,0.5,1\) \\
How does receptor activation affect redistribution? & Replace \(k_3\)
by \(\vartheta_{\rm E}k_3\) in receptor activation and EGF uptake.
& \(\vartheta_{\rm E}=0,0.25,0.5,0.75,1\) \\ \hline
\end{tabularx}
\end{table}

\subsubsection{Redistribution without local population growth}
\label{sec:mitomycin-control}
Does the trough--peak density profile require local cell production?
Mitomycin-treated MCF10A cells retain directed migration under
confinement \cite{deygas2018redox}. To examine the contribution of
growth in our model, we introduce two switches in the density equation:
\begin{equation}
\label{eq:mitomycin-control}
 \partial_tN=\alpha_1\Delta_rN
 -\frac{\vartheta_{\rm a}}r\partial_r
    \left[r\sigma(z^*)N\partial_ru\right]
 +\vartheta_{\rm p}G(x^*,N,u)N.
\end{equation}
Oxygen consumption and EGF signalling are retained in every case.
Setting \(\vartheta_{\rm p}=0\) removes both division and
density-dependent death. This reaction-free control isolates
redistribution of existing cells and represents an idealization of
proliferation inhibition. The additional switch
\(\vartheta_{\rm a}=0\) is a model ablation that isolates diffusion.

\begin{figure}[htbp]
  \centering
  \includegraphics[width=\textwidth]{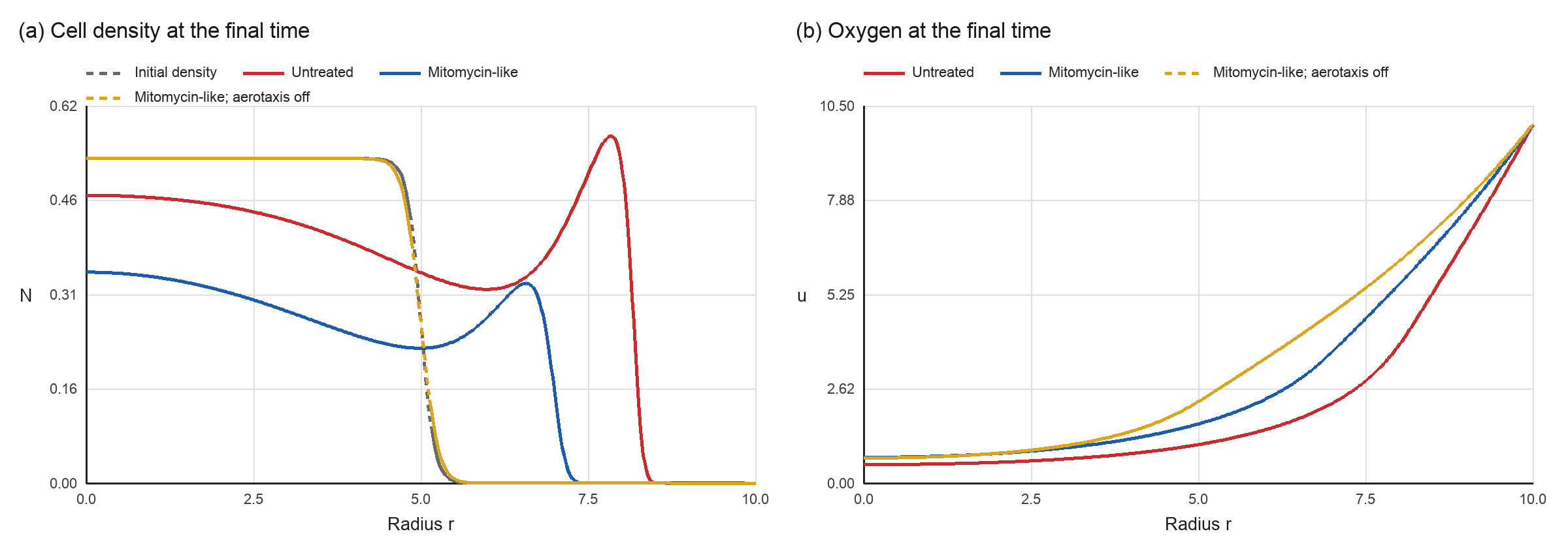}
  \caption{Local-reaction and aerotaxis controls at \(T=5\).
  Red: reference case \((\vartheta_{\rm p},\vartheta_{\rm a})=(1,1)\);
  blue: reaction removed, \((0,1)\); yellow dashed: reaction and
  aerotaxis removed, \((0,0)\).
  (a) Cell density, with the common initial profile in grey dashed
  lines. The trough--peak structure persists with reaction removed.
  (b) Oxygen profiles; cellular oxygen consumption is retained
  throughout.}
  \label{fig:mitomycin-control}
\end{figure}

Figure~\ref{fig:mitomycin-control} compares the reference case
\((1,1)\), the reaction-free case \((0,1)\), and the case with both
reaction and aerotaxis removed \((0,0)\). With aerotaxis retained,
interior depletion and an aggregation peak persist after removal of the
local reaction. Removing aerotaxis as well leaves only weak diffusive
smoothing. Oxygen remains nonuniform in all three cases. Thus directed
redistribution is sufficient to generate the non-monotone profile in
this setting. Growth affects the extent of expansion but is not needed
for the peak to form, consistent with the qualitative experimental
observation.

\subsubsection{Respiration and the self-generated oxygen environment}
\label{sec:respiration-activity-sweep}
How does respiratory activity affect collective redistribution? In confined clusters, inhibiting respiration reduces hypoxia and weakens outward migration \cite{deygas2018redox,mikaelian2022egfr}. Yet respiration-deficient cells can still migrate along an oxygen gradient generated by neighbouring respiring cells \cite{deygas2018redox}. Motivated by these observations, we vary respiratory activity in the model and compare the resulting oxygen, EGF and cell-density profiles.

We scale the aerobic contribution \(h_2\) by
\(\theta\in[0,1]\) in both growth and oxygen consumption:
\begin{equation}
\label{eq:respiration-activity-sweep}
\begin{aligned}
 G_\theta(x^*,N,u)&=h_1(x^*)+\theta h_2(x^*,u)-\kappa N,\\
 0&=\alpha_2\Delta_ru-\xi_1u-\theta\eta_1h_2(x^*,u)N.
\end{aligned}
\end{equation}
The intracellular equilibrium relations, EGF equation and sensitivity
law \(\sigma\) retain their form. At \(\theta=0\), cellular oxygen
consumption vanishes, but background loss \(\xi_1>0\) still permits
an oxygen gradient.

\begin{figure}[htbp]
  \centering
  \includegraphics[width=\textwidth]{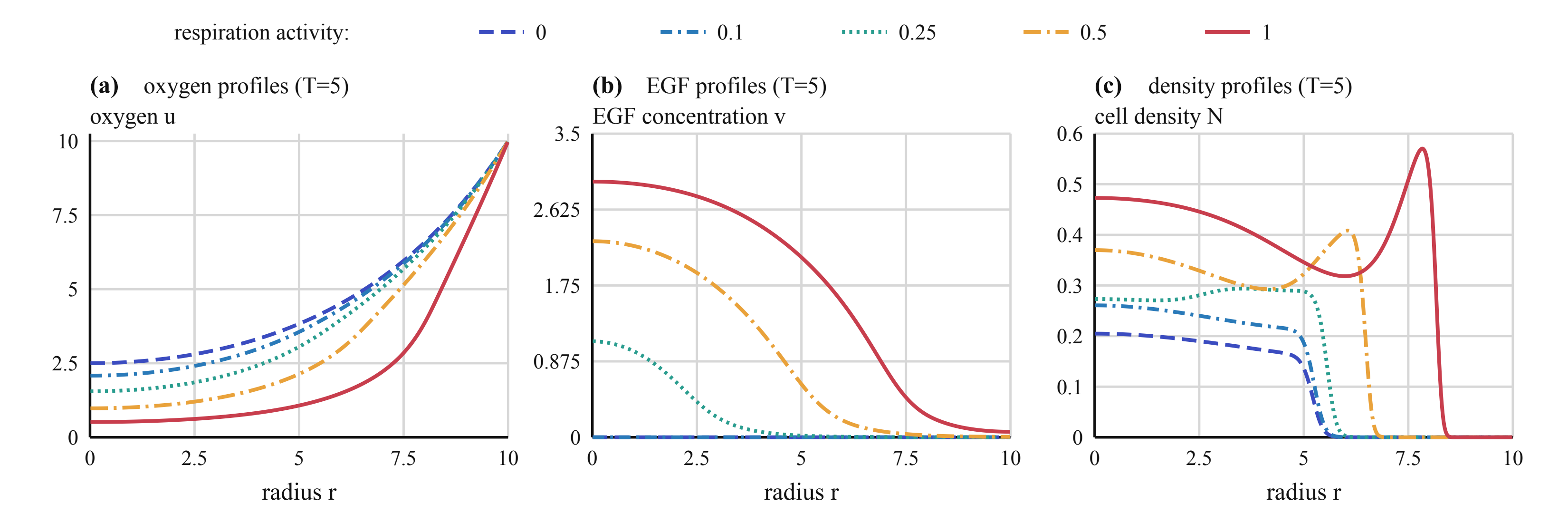}
  \caption{Respiratory-activity sweep at \(T=5\), for
  \(\theta\in\{0,0.1,0.25,0.5,1\}\).
  (a) Oxygen: increasing respiration deepens central depletion.
  (b) EGF: the selected solution is zero for \(\theta=0,0.1\) and
  positive for the three larger values.
  (c) Cell density: the profiles change from monotone to increasingly
  pronounced trough--peak structures. Colours and line styles indicate
  the same activity levels in every panel.}
  \label{fig:respiration-activity-sweep}
\end{figure}

Across \(\theta\in\{0,0.1,0.25,0.5,1\}\), higher respiratory
activity deepens central hypoxia and steepens the oxygen rise near the
cluster edge (Figure~\ref{fig:respiration-activity-sweep}). The selected
EGF solution is zero for \(\theta=0,0.1\) and positive for the three
larger values. On the zero branch, \(y^*=z^*=0\) and
\(\sigma(z^*)=0\), so a residual oxygen gradient alone does not produce
aerotaxis in this model. The density profile is monotone in these two
runs, develops a shallow trough--peak modulation at \(\theta=0.25\),
and has increasingly pronounced peaks at \(\theta=0.5,1\).

The response is consistent with weaker redistribution after respiratory
inhibition. Its mechanism in these computations includes changes in
oxygen depletion, aerobic growth and the selected EGF state. The sweep
therefore probes their coupled feedback; it does not isolate an effect
of gradient strength alone. The preceding reaction-free control
establishes separately that a peak can persist without local growth.

\subsubsection{EGFR activation and the strength of redistribution}
\label{sec:egfr-activation-sweep}
With oxygen gradients available, how does receptor activation affect
the population response? EGFR inhibition by cetuximab suppresses
aerotaxis in the primary breast-tumour cells tested by
\citet{mikaelian2022egfr}. We represent reduced receptor activation by
replacing \(k_3\) throughout the reduced model with
\(\vartheta_{\rm E}k_3\), where \(\vartheta_{\rm E}\in[0,1]\).
This changes both the activated-EGFR equilibrium and receptor-mediated
EGF uptake:
\begin{equation}
\label{eq:egfr-activation-control}
\begin{aligned}
 z^*&=\frac{\vartheta_{\rm E}k_3v}{d_2},\\
 0&=\alpha_3\Delta_rv+\eta_2Nf_3(y^*)
       -(d_1+\eta_3\vartheta_{\rm E}k_3N)v.
\end{aligned}
\end{equation}
The equilibrium \(y^*\) is evaluated with the updated \(z^*\).
The density and oxygen equations retain their form, and the same
sensitivity law \(\sigma\) acts on the changed receptor state.

\begin{figure}[htbp]
  \centering
  \includegraphics[width=\textwidth]{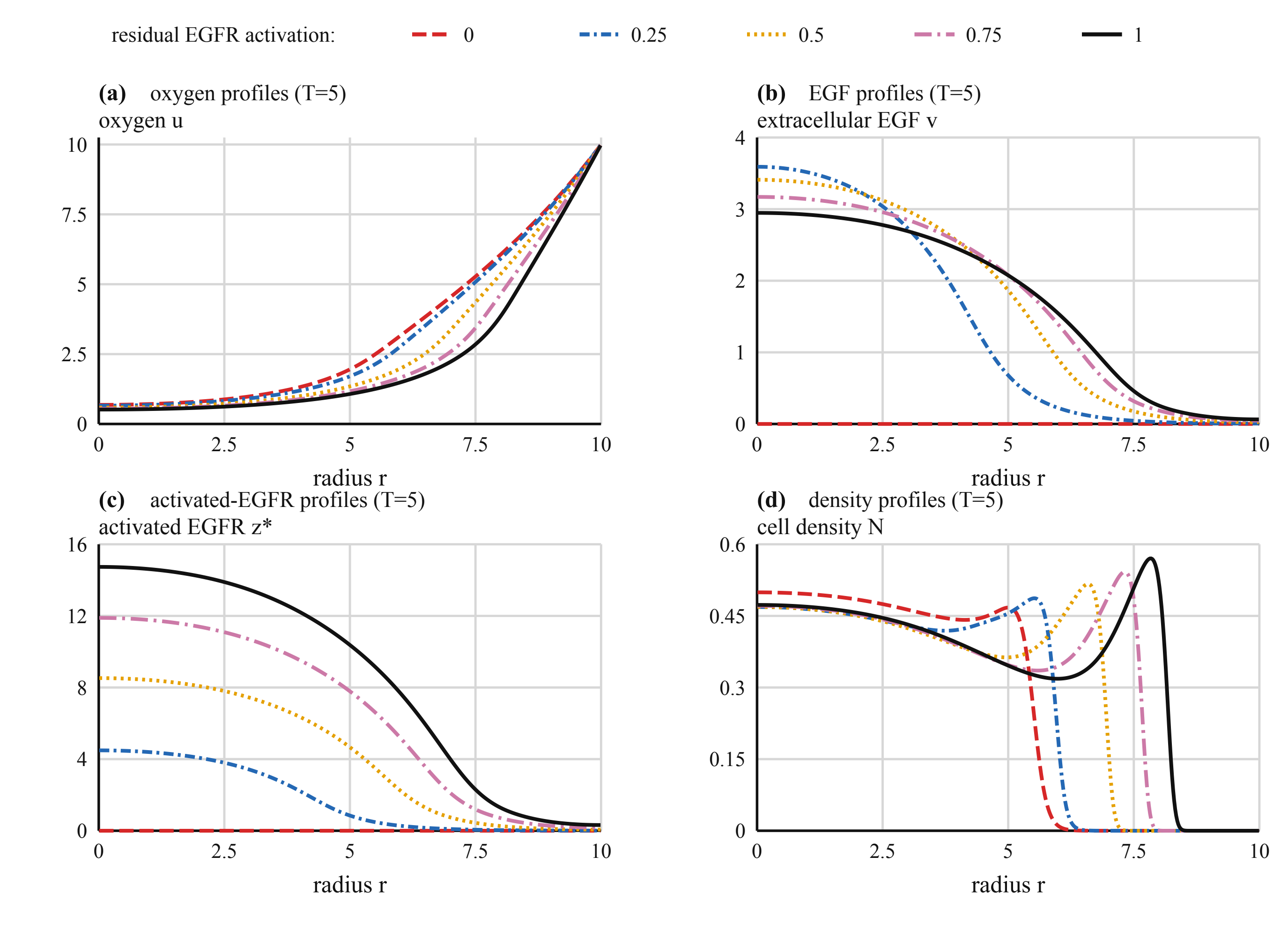}
  \caption{Residual EGFR activation at \(T=5\), for
  \(\vartheta_{\rm E}\in\{0,0.25,0.5,0.75,1\}\).
  (a) Oxygen, (b) extracellular EGF, (c) activated EGFR
  \(z^*=\vartheta_{\rm E}k_3v/d_2\), and (d) cell density.
  Complete inhibition removes EGF and aerotaxis. Among the positive
  activation levels, activated EGFR and the density peak increase while
  central extracellular EGF decreases. Colours and line styles denote
  the same activation levels in every panel.}
  \label{fig:egfr-activation-sweep}
\end{figure}

Figure~\ref{fig:egfr-activation-sweep} compares
\(\vartheta_{\rm E}\in\{0,0.25,0.5,0.75,1\}\).
Complete inhibition gives \(z^*=y^*=0\), and the no-flux EGF problem
has solution \(v=0\). Consequently, aerotaxis vanishes while diffusion
and local population growth and death remain.
The shallow trough--peak structure in this case arises
from the remaining reaction--diffusion dynamics, with spatially varying
oxygen-dependent growth; it does not indicate residual aerotaxis.
The four positive
activation levels give positive EGF profiles. Among these runs,
increasing \(\vartheta_{\rm E}\) raises \(z^*\), deepens the density
trough and produces a stronger peak farther from the centre.
Central extracellular EGF nevertheless decreases: its level reflects
both secretion and receptor-mediated uptake, whereas the response
depends on the activated receptor state. Thus extracellular EGF alone
does not indicate the strength of aerotactic redistribution.

These results describe EGFR-dependent aerotaxis. Some established breast cancer cell lines exhibit EGFR-independent aerotaxis \cite{mikaelian2022egfr}, which is not included in the present model.

Together, the numerical controls show that a density trough and an aggregation peak can persist when local proliferation and death are removed but aerotaxis is retained. They also illustrate two ways in which redistribution can change: respiratory activity alters the oxygen environment, while EGFR activation regulates the cellular response to an oxygen gradient. Appendix~\ref{sec:size-dependent-redistribution} reports a complementary comparison across initial cluster sizes.

The MCF10A confinement assay used EGF-supplemented medium, and cells lacking both HIF1A and HIF2A retained aerotaxis \cite{deygas2018redox}. In the simulations, by contrast, cellular secretion is the only source of EGF. This setting allows us to examine how a possible HIF-dependent secretion feedback affects collective migration.

\section{Formation of non-monotone fronts under aerotactic transport}
\label{sec:global-aerotactic-homotopy}

In the radial simulations of Section~\ref{sec:experiments}, a density trough and an aggregation peak persist when local proliferation and death are removed but aerotaxis is retained. We now ask how spatial variation in the aerotactic velocity can produce this shape. To isolate the transport mechanism, we study a one-dimensional density front across a prescribed oxygen transition moving at fixed speed. We use a recursive expansion in aerotactic strength to track the deformation of a monotone Fisher--KPP front and compare the reconstructed profiles with directly computed nonlinear waves.

\subsection{A simplified front model across an oxygen transition}
\label{subsec:hom-canonical-reduction}
We simplify \eqref{eqn: reduced density model} in two steps. First,
on a nontrivial nonnegative EGF branch, we assign a constant sensitivity
\(\chi>0\) to every activated state, while retaining zero sensitivity
when \(z=0\). Positivity of EGF on this branch gives \(z^*>0\), so
the density and oxygen equations close without resolving EGF. Second,
we assume \(f_1(u)/k_2\ll1\) throughout the supplied oxygen range.
Then \(x^*\simeq k^*=k_1/k_2\), and anaerobic division
approaches \(\varphi=h_1(k^*)\), the maximal anaerobic division rate,
while aerobic division and cellular oxygen consumption are negligible.
The population reaction becomes logistic, with carrying
density \(K=\varphi/\kappa\). These approximations and the change of
scales are detailed in Appendix~\ref{app:wave-model-reduction}.

Using \(K\) and the supplied oxygen level as density and oxygen scales,
the dimensionless model is
\begin{subequations}
\label{eq:hom-dimensionless-model}
\begin{align}
 N_t&=D_NN_{ss}+gN(1-N)
       -\varepsilon_{\mathrm a}\chi_{\rm a}(Nu_s)_s,
 \label{eq:hom-density-pde}\\
 0&=\lambda_{\rm ox}^2u_{ss}-u+q(t,s).
 \label{eq:hom-oxygen-pde}
\end{align}
\end{subequations}
Here \(s\in\mathbb R\), \(D_N\) is cell diffusivity, \(g\) is the
growth rate, \(\lambda_{\rm ox}\) is the oxygen transition length,
and \(\chi_{\rm a}\) is a reference sensitivity. We vary the drift
through \(\varepsilon_{\mathrm a}\geq0\): zero removes aerotaxis and
one specifies the target problem. This parameter is independent of the
relaxation parameters \(\varepsilon_p,\tau\).

We prescribe a speed \(c>2\sqrt{D_Ng}\), above the
Fisher--KPP minimum. In the moving coordinate \(\zeta=s-ct\), we choose
\begin{equation}
 q(t,s)=U_0H(\zeta),\qquad U_0=1,
 \label{eq:hom-step-source}
\end{equation}
where \(H\) is the Heaviside step function. This supply maintains an
oxygen-poor region behind the transition and an oxygen-supplied region
ahead. The moving source replaces the radial boundary
supply of Section~\ref{sec:numerical-results}. The front calculations
use dimensionless parameters chosen for this one-dimensional setting.

Writing \(N=N(\zeta)\), \(u=u(\zeta)\), and using primes for
\(\zeta\)-derivatives, the quasi-steady oxygen equation gives
\begin{equation}
 u(\zeta)=
 \begin{cases}
  \dfrac{U_0}{2}e^{\zeta/\lambda_{\rm ox}},&\zeta<0,\\[1mm]
  U_0\left(1-\dfrac12e^{-\zeta/\lambda_{\rm ox}}\right),&\zeta\geq0,
 \end{cases}
 \qquad
 u'(\zeta)=\frac{U_0}{2\lambda_{\rm ox}}
 e^{-|\zeta|/\lambda_{\rm ox}}.
 \label{eq:hom-explicit-oxygen}
\end{equation}
The oxygen gradient is positive and largest at \(\zeta=0\). It sets
the reference drift
\begin{equation}
 b(\zeta):=\chi_{\rm a}u'(\zeta)
 =\frac{\chi_{\rm a}U_0}{2\lambda_{\rm ox}}
 e^{-|\zeta|/\lambda_{\rm ox}}.
 \label{eq:hom-drift}
\end{equation}
The density front therefore satisfies
\begin{equation}
 \begin{aligned}
 D_NN_{\varepsilon_{\mathrm a}}''+cN_{\varepsilon_{\mathrm a}}'
 +gN_{\varepsilon_{\mathrm a}}(1-N_{\varepsilon_{\mathrm a}})
 -\varepsilon_{\mathrm a}(bN_{\varepsilon_{\mathrm a}})'&=0,\\
 N_{\varepsilon_{\mathrm a}}(-\infty)=1,\qquad
 N_{\varepsilon_{\mathrm a}}(+\infty)&=0.
 \end{aligned}
 \label{eq:hom-wave-equation}
\end{equation}
We solve the equation on either side of the oxygen
interface and match \(N_{\varepsilon_{\mathrm a}}\) and
\(N_{\varepsilon_{\mathrm a}}'\) continuously at \(\zeta=0\).
The far fields retain the Fisher--KPP equation because the drift decays
away from the oxygen transition.

\subsection{Aerotactic deformation of the monotone front}
\label{subsec:hom-recursion}
The drift points towards higher oxygen throughout,
but its spatial variation can deform the front. Expanding the
aerotactic flux gives
\begin{equation}
 -\varepsilon_{\mathrm a}(bN)'
 =-\varepsilon_{\mathrm a}bN'
  -\varepsilon_{\mathrm a}b'N.
 \label{eq:hom-transport-decomposition}
\end{equation}
On the left of the oxygen transition, \(b'>0\): cells farther ahead
move faster, producing local dilution. On the right, \(b'<0\): the
decreasing velocity produces local compression. The term involving
\(b'\) is part of the conservative transport flux, not an additional
growth or death process. Its balance with diffusion, advection and
logistic reaction can generate a trough followed by a peak.

We keep the wave speed fixed and follow the deformation
of the front as the aerotactic strength increases from zero. We seek
the expansion
\begin{equation}
 N_{\varepsilon_{\mathrm a}}(\zeta)
 =\sum_{n=0}^{\infty}\varepsilon_{\mathrm a}^{n}W_n(\zeta).
 \label{eq:hom-series}
\end{equation}
The leading term \(W_0\) is the monotone Fisher--KPP front
at the chosen speed. Because the prescribed oxygen transition breaks
translation symmetry when aerotaxis is present, we compare profiles by
imposing the same density level at a fixed position relative to that
transition:
\begin{equation}
 N_{\varepsilon_{\mathrm a}}(\zeta_\phi)=N_\phi,
 \qquad \zeta_\phi<0,\quad 0<N_\phi<1.
 \label{eq:hom-phase-condition}
\end{equation}

For an explicit baseline, we use the special Fisher--KPP speed
\begin{equation}
 \omega_F:=\sqrt{\frac{g}{6D_N}},\qquad
 c=5D_N\omega_F=5\sqrt{\frac{D_Ng}{6}}.
 \label{eq:hom-az-speed}
\end{equation}
The corresponding Ablowitz--Zeppetella front
\cite{ablowitz1979explicit} is
\begin{equation}
 W_0(\zeta)=\frac{1}{(1+C_\phi e^{\omega_F\zeta})^2},
 \qquad C_\phi=(N_\phi^{-1/2}-1)e^{-\omega_F\zeta_\phi}.
 \label{eq:hom-leading-wave}
\end{equation}
Define the linearized operator
\begin{equation}
 \mathcal L\phi:=D_N\phi''+c\phi'+g(1-2W_0)\phi.
 \label{eq:hom-linearized-operator}
\end{equation}
Matching powers of \(\varepsilon_{\mathrm a}\) in
\eqref{eq:hom-wave-equation} gives the recursive problems
\begin{equation}
 \mathcal LW_n=\mathcal F_n,\qquad
 \mathcal F_n=(bW_{n-1})'
       +g\sum_{j=1}^{n-1}W_jW_{n-j},\qquad n\geq1.
 \label{eq:hom-recursion}
\end{equation}
In particular,
\begin{equation}
 \mathcal LW_1=(bW_0)',\qquad
 \mathcal LW_2=(bW_1)'+gW_1^2.
 \label{eq:hom-first-orders}
\end{equation}
The first correction describes the response to drift acting on the
baseline front. Higher orders include drift acting on the preceding
correction and the nonlinear reaction between lower-order terms.
The leading term \(W_0\) already satisfies the end
states in \eqref{eq:hom-wave-equation} and the fixed level in
\eqref{eq:hom-phase-condition}. The corrections therefore satisfy
\begin{equation}
 W_n(-\infty)=W_n(+\infty)=0,\qquad
 W_n(\zeta_\phi)=0,\qquad n\geq1.
 \label{eq:hom-coefficient-conditions}
\end{equation}

Differentiating the wave equation at zero aerotaxis
gives \(\mathcal LW_0'=0\). When we write \(W_n=W_0'(W_n/W_0')\)
in \eqref{eq:hom-recursion}, this identity cancels the term
proportional to the quotient itself. The resulting first-order
equation for \((W_n/W_0')'\) is written in divergence form in
\eqref{eq:hom-reduction-identity} of Appendix~\ref{app:wave-recursion-proof}.
The inner integration below determines this derivative from the
vanishing boundary term at \(-\infty\), as in
\eqref{eq:hom-once-integrated-recursion}. The outer integration
recovers the quotient with value zero at \(\zeta_\phi\), as required by
\(W_n(\zeta_\phi)=0\). Multiplying by \(W_0'\) gives
\begin{equation}
 W_n(\zeta)=\frac{W_0'(\zeta)}{D_N}
 \int_{\zeta_\phi}^{\zeta}\!\int_{-\infty}^{s}
 \frac{e^{c(\eta-s)/D_N}W_0'(\eta)\mathcal F_n(\eta)}
 {[W_0'(s)]^2}\,\mathrm d\eta\,\mathrm ds.
 \label{eq:hom-whole-line-formula}
\end{equation}
The profiles \(W_n,W_n'\) are continuous at \(\zeta=0\).
Their decay at \(+\infty\) follows from the weighted
estimate for this representation in Lemma~\ref{lem:hom-green-operator}.

Since \(W_0'\) tends to zero at both ends, an unweighted bound on
the change in slope does not ensure that the perturbed front remains
monotone in the far field. We therefore use a weighted \(C^1\) space
\(X\) whose weight matches the two decay rates of \(W_0'\).
It consists of functions \(h\in C^1(\mathbb R)\) with
\(h(\zeta_\phi)=0\) and finite norm
\begin{equation}
 \|h\|_X=\sup_{\zeta\in\mathbb R}
 \frac{|h(\zeta)|+|h'(\zeta)|}{\psi_X(\zeta)},\qquad
 \psi_X(\zeta)=
 \begin{cases}
 e^{\omega_F\zeta},&\zeta\leq0,\\
 e^{-2\omega_F\zeta},&\zeta>0.
 \end{cases}
 \label{eq:hom-convergence-norm}
\end{equation}
Under a decay condition on the drift, we prove that,
for sufficiently weak aerotaxis, the recursive series converges in
\(X\) and the resulting density front remains strictly decreasing.
The precise result is stated below and proved in
Appendix~\ref{app:wave-recursion-proof}.

\begin{proposition}[Convergence and monotonicity near the Fisher--KPP front]\label{prop:hom-local-convergence}
At the speed \eqref{eq:hom-az-speed}, assume that the drift decays
faster than \(\lvert W_0'\rvert\) as \(\zeta\to-\infty\), that is,
\begin{equation}
 \lambda_{\rm ox}^{-1}>\omega_F.
 \label{eq:hom-localization-condition}
\end{equation}
Then the correction series
\(\sum_{n\geq1}\varepsilon_{\mathrm a}^{n}W_n\) converges absolutely
in the exponentially weighted space \(X\) defined by
\eqref{eq:hom-convergence-norm} for sufficiently small
\(|\varepsilon_{\mathrm a}|\).
The resulting front \(N_{\varepsilon_{\mathrm a}}\) depends analytically
on \(\varepsilon_{\mathrm a}\) and is the unique solution of
\eqref{eq:hom-wave-equation} and \eqref{eq:hom-phase-condition} in
a neighbourhood of \(W_0\) in \(W_0+X\).
For sufficiently small real \(\varepsilon_{\mathrm a}\), the front
is strictly decreasing on \(\mathbb R\).
\end{proposition}

\begin{remark}[Extension to other fixed wave speeds]
The recursion and the conclusions of
Proposition~\ref{prop:hom-local-convergence} extend to any fixed speed
\(c>2\sqrt{D_Ng}\) for which the prescribed drift decays faster than
\(\lvert W_0'\rvert\) as \(\zeta\to-\infty\), where \(W_0\) is the
Fisher--KPP front at that speed. The proof does not require an explicit
formula for \(W_0\); the weights are chosen to match the decay rates
of \(W_0'\) at both ends, as detailed in
Appendix~\ref{app:wave-recursion-proof}.
\end{remark}

Proposition~\ref{prop:hom-local-convergence} thus establishes a
monotone regime at small aerotactic strengths. At the speed
\eqref{eq:hom-az-speed}, we next use numerical solutions to examine
the loss of monotonicity as aerotaxis strengthens and to assess
how well finite truncations recover the resulting trough and peak.

\subsection{Reconstruction of the nonlinear front}
\label{subsec:hom-numerical-validation}
We compare finite reconstructions
\begin{equation}
 N^{[m]}(\zeta;\varepsilon_{\mathrm a})
 :=\sum_{n=0}^{m}\varepsilon_{\mathrm a}^{n}W_n(\zeta)
 \label{eq:hom-truncated-series}
\end{equation}
with a directly computed nonlinear solution
\(N_{\rm num}(\zeta;\varepsilon_{\mathrm a})\) of
\eqref{eq:hom-wave-equation}.
For both computations we use the following parameters,
including a common wave speed and fixed density level:
\begin{equation}
 \begin{gathered}
 D_N=1,\quad g=0.05,\quad \chi_{\rm a}=2.1,\quad
 \lambda_{\rm ox}=1,\quad U_0=1,\\
 c=5\sqrt{g/6},\qquad(\zeta_\phi,N_\phi)=(-4,0.5).
 \end{gathered}
 \label{eq:hom-validation-parameters}
\end{equation}
The numerical method, far-field implementation and step-refinement
checks are given in Appendix~\ref{app:wave-flux-formulation}.

\begin{figure}[htbp]
 \centering
 \includegraphics[width=\textwidth]
 {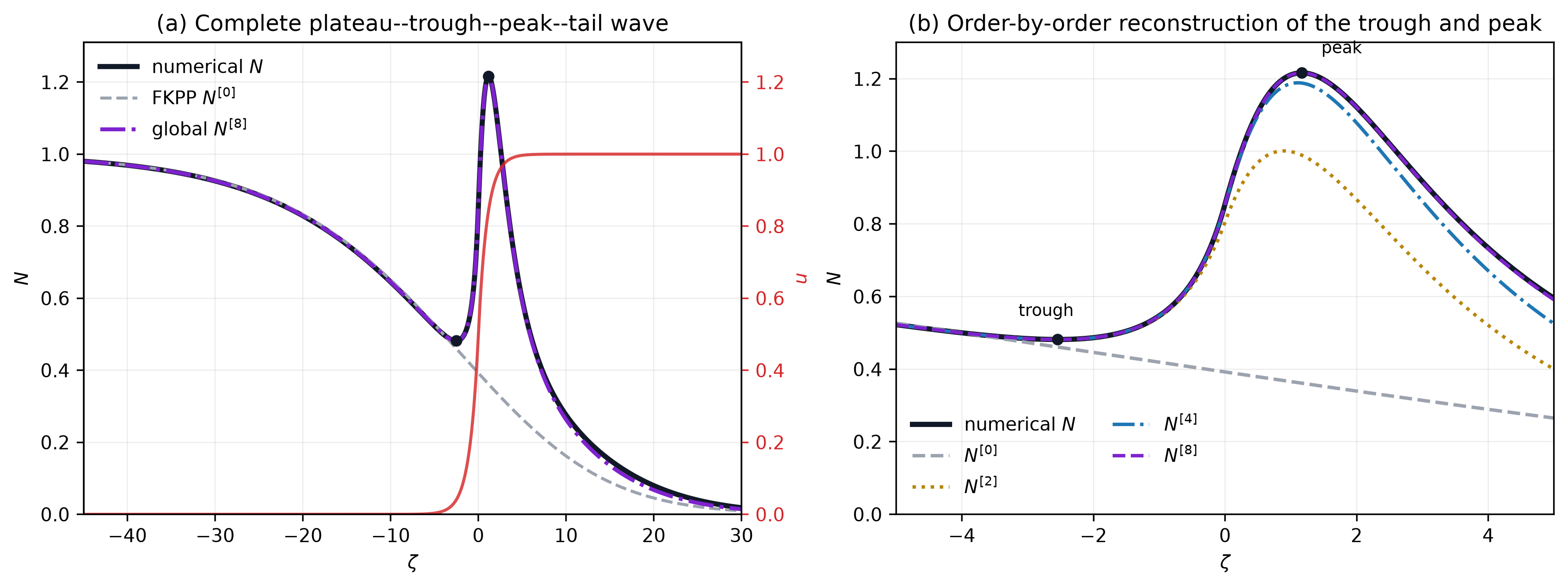}
 \caption{Reconstruction of the nonlinear travelling wave at
 \(\varepsilon_{\mathrm a}=1\) with the parameters in
 \eqref{eq:hom-validation-parameters}.
 (a) Direct numerical density \(N_{\rm num}\) (black), Fisher--KPP
 leading term \(N^{[0]}\) (grey), and eighth-order approximation
 \(N^{[8]}\) (purple).  The prescribed oxygen profile is shown in red
 on the right axis.
 (b) Detail of the trough--peak region, comparing orders \(0,2,4,8\)
 with the direct numerical wave; the marked points are its trough
 and peak.}
 \label{fig:global-homotopy-comparison}
\end{figure}

At the target strength \(\varepsilon_{\mathrm a}=1\), the nonlinear
front has a trough near \(\zeta=-2.54\) and a peak near
\(\zeta=1.17\), on opposite sides of the maximum oxygen gradient.
The peak density is approximately \(1.216\), above the normalized
carrying density. This excess reflects transport-driven accumulation
balanced by diffusion and reaction; logistic growth alone does not
produce it from the monotone baseline.
Figure~\ref{fig:global-homotopy-comparison} shows that the second-order
profile already has a trough and a peak, while higher orders improve
their amplitudes and the right tail. The eighth-order profile closely
reconstructs the nonlinear wave across the displayed domain.

We quantify accuracy on \(\Omega_{\rm cmp}=[-8,12]\) using
\begin{align}
 E_\infty^{[m]}&:=\left\|N^{[m]}-N_{\rm num}\right\|_{L^\infty(\Omega_{\rm cmp})},
 \label{eq:hom-max-error}\\
 E_2^{[m]}&:=\frac{\left\|N^{[m]}-N_{\rm num}\right\|_{L^2(\Omega_{\rm cmp})}}
 {\left\|N_{\rm num}\right\|_{L^2(\Omega_{\rm cmp})}},
 \label{eq:hom-relative-error}
\end{align}
with all profiles evaluated at the same aerotactic strength.
Table~\ref{tab:hom-truncation-errors} shows decreasing errors with
order at \(\varepsilon_{\mathrm a}=1\), together with recovery of the
nonlinear peak--trough amplitude. At order eight, the maximum error is
approximately \(0.0144\), and the relative \(L^2\) error is
\(0.98\%\).

\begin{table}[htbp]
 \centering
 \caption{Errors and peak--trough amplitudes of successive truncations at
 \(\varepsilon_{\mathrm a}=1\).  The amplitude is the difference between
 the local peak and trough of each profile; the zeroth-order profile
 is monotone.  The final row gives the numerical reference amplitude.}
 \label{tab:hom-truncation-errors}
\begin{tabular}{@{}rrrr@{}}
 \toprule
 Order \(m\) & \(E_\infty^{[m]}(1)\) & \(E_2^{[m]}(1)\)
 & Peak--trough amplitude \\
 \midrule
 0 & 0.855993 & 0.545662 & -- \\
 2 & 0.254637 & 0.226178 & 0.519590 \\
 4 & 0.082988 & 0.083254 & 0.707210 \\
 6 & 0.034358 & 0.028853 & 0.732553 \\
 8 & 0.014419 & 0.009843 & 0.734546 \\
 Numerical wave & -- & -- & 0.734671 \\
 \bottomrule
 \end{tabular}
\end{table}

The trough and peak seen at unit strength emerge on
opposite sides of the oxygen interface near
\(\varepsilon_{\mathrm a}=0.08981\) along the computed branch.
Appendix~\ref{app:wave-onset} describes how the two extrema separate
just above onset: to leading order, their separation is linear in the
excess aerotactic strength, while their density difference is quadratic.

The eighth-order reconstruction gives a relative \(L^2\) error below \(1\%\) at every sampled strength up to \(\varepsilon_{\mathrm a}=1\) and an error of approximately \(2.4\%\) at \(\varepsilon_{\mathrm a}=1.10\). The profiles and errors in Appendix~\ref{app:wave-additional-results} illustrate the accuracy of the reconstruction for both monotone and non-monotone fronts. The fixed-speed analysis thus complements the radial simulations by showing how local dilution and compression from a spatially varying aerotactic drift interact with diffusion and growth to shape the trough and peak.
\section{Conclusions}
\label{sec:conclusions}

To understand breast cancer aerotaxis at the population level, it is necessary to distinguish the oxygen gradient that directs migration from the intracellular state that regulates the response. These are coupled: as cells move, they change where oxygen is consumed and thereby modify the cue to which they respond. Our phenotype-structured model links this feedback to single-cell regulation by tracking the distribution of intracellular states at each position. In the model, HIF connects oxygen availability to cell growth and oxygen consumption, while EGF-dependent EGFR activation modulates aerotactic sensitivity. Under fast intracellular and environmental relaxation, we can represent these regulatory effects through a local equilibrium phenotype that varies with oxygen and EGF, without tracking the full distribution of cell states. The resulting reduced model closely reproduces the full model’s radial profiles at short relaxation times.

Knowing the direction of migration does not, however, tell us where cells will accumulate. In the simulations, a density trough and an aggregation peak formed even when local proliferation and death were removed. The fixed-speed wave analysis shows how movement towards higher oxygen can produce both features. Across the prescribed oxygen transition, the rise and fall of the aerotactic drift contribute to local dilution and compression, respectively. Their balance with diffusion and growth can turn a monotone front into a trough--peak profile. The recursive expansion quantifies this change in shape: we establish convergence at small aerotactic strengths, and finite reconstructions from the same coefficients closely match the directly computed nonlinear waves even at the strongest aerotaxis considered. A density peak therefore need not mark a region where cells proliferate faster; it can emerge because cells moving in the same direction are redistributed unevenly.

Agreement in density profiles alone does not establish which regulatory processes are at work. In future work, we aim to use parameter inference and data assimilation to connect the model with experimental measurements and test the proposed feedbacks quantitatively.

\backmatter

\bmhead{Acknowledgements}
The authors thank Tommaso Lorenzi and Jian-Guo Liu for their helpful suggestions. 

\section*{Statements and Declarations}

\bmhead{Funding}
\textit{Y.~Feng was partially supported by the NSFC Youth Program
(Grant No.~12501669), the National Key Research and Development Program
of China (Grant No.~2021YFA1001200), and the NSFC International
Collaboration Fund for Creative Research Teams (Grant No.~W2541005).
L.~Zhang was supported by the National Natural Science Foundation of
China (Grant Nos.~12225102, T2321001, and 12288101) and the National Key
Research and Development Program of China (Grant No.~2024YFA0919500).
Z.~Zhou was supported by the National Key Research and Development
Program of China (Grant No.~2021YFA1001200), the Zhejiang Provincial
Natural Science Foundation of China (Grant No.~QKWL25A0501), and the
Fundamental and Interdisciplinary Disciplines Breakthrough Plan of the
Ministry of Education of China (Grant No.~JYB2025XDXM502).}

\bmhead{Competing interests}
\textit{The authors declare that they have no competing interests.}


\bmhead{Data availability}
\textit{No new experimental data were collected in this study.}

\bmhead{Code availability}
\textit{The Python code used to compare the full and reduced models and to conduct the radial numerical experiments is available on GitHub at https://github.com/danielwsn/Breast-Cancer-Aerotaxis. The repository also includes plotting scripts and reference profiles.}

\begin{appendices}
\renewcommand{\theHequation}{appendix.\thesection.\arabic{equation}}
\renewcommand{\thefigure}{\thesection.\arabic{figure}}
\renewcommand{\theHfigure}{appendix.\thesection.\arabic{figure}}
\renewcommand{\thetable}{\thesection.\arabic{table}}
\renewcommand{\theHtable}{appendix.\thesection.\arabic{table}}

\section{Intracellular admissibility and stability}
\label{app:intracellular-stability}

\begin{proof}[Proof of Proposition~\ref{prop:single-cell-stability}]
Fix \(u,v\geq0\) and use the intracellular time
\(s=t/\varepsilon_p\). Primes in this proof denote differentiation
with respect to \(s\). Set \(a=k_2+f_1(u)>0\) and
\(H=x-y\). Equation~\eqref{eqn:celldynamics-model} gives
\begin{equation}
 H'=k_1-\bigl(a+f_2(z)\bigr)H,\qquad
 y'=f_2(z)H-ay,\qquad z'=k_3v-d_2z.
 \label{eq:single-cell-unbound-hif}
\end{equation}
Each derivative is nonnegative when its corresponding variable
\(H,y,z\) vanishes and the other variables are nonnegative.
Consequently \(H,y,z\geq0\) is invariant, equivalently
\(\pp\in\mathcal P\). The independent total-HIF and receptor
equations give
\[
 x(s)-x^*=(x(0)-x^*)e^{-as},\qquad
 z(s)-z^*=(z(0)-z^*)e^{-d_2s}.
\]
Together with \(0\leq y\leq x\), these identities give boundedness
and global existence. With the variables ordered as \((x,z,y)\),
the equilibrium Jacobian is triangular, with eigenvalues
\begin{equation}
 -a,\qquad -d_2,\qquad -\bigl(a+f_2(z^*)\bigr).
 \label{eq:single-cell-eigenvalues}
\end{equation}
They are strictly negative, so the equilibrium is locally
asymptotically stable.

To prove attraction of the remaining component, set \(e(s)=y(s)-y^*\).
Then
\begin{equation}
 e'+\bigl(a+f_2(z(s))\bigr)e=b(s),
 \label{eq:single-cell-active-hif-linear-form}
\end{equation}
where
\[
 b(s)=f_2(z(s))(x(s)-x^*)
 +(x^*-y^*)\bigl(f_2(z(s))-f_2(z^*)\bigr).
\]
Since \(z(s)\) remains in a compact interval and \(f_2\in C^1\),
the explicit decay above implies \(|b(s)|\leq Ce^{-\mu s}\), with
\(\mu=\min\{k_2,d_2\}>0\). Using \(a+f_2(z(s))\geq k_2\)
and variation of constants gives
\[
 |e(s)|\leq e^{-k_2s}|e(0)|
  +C\int_0^s e^{-k_2(s-\zeta)}e^{-\mu\zeta}\,d\zeta
 \leq\bigl(|e(0)|+Cs\bigr)e^{-\mu s}\longrightarrow0.
\]
All components converge to equilibrium. Together with local stability
this proves global asymptotic stability in \(\mathcal P\).
\end{proof}

The invariance argument in \eqref{eq:single-cell-unbound-hif} also
applies to nonnegative time-dependent environmental inputs.
For the population support bound, the first component of \(\Ufield\) at
\(x=k^*=k_1/k_2\) is \(-f_1(u)k^*\leq0\). Thus the subset
\(\{\pp\in\mathcal P:x\leq k^*\}\) is invariant as well.

\section{Derivation of phenotype transport from a scattering equation}
\label{sec: Derivation of the macroscopic density model}
This appendix constructs an auxiliary scattering equation whose formal
hyperbolic limit gives the phenotype transport law and characteristics
in Section~\ref{sec: The density model}.  We use the vector field
\(\Ufield(\pp;u,v)\) defined in \eqref{eqn:celldynamics-model}.  Spatial movement,
growth and environmental dynamics remain those of
\eqref{eqn: density model}.

The calculation is performed in \(\mathbb R^3\), after extending \(\Ufield\)
outside \(\mathcal P\) and retaining the same notation.  It identifies
the transport law in the interior of \(\mathcal P\), not the phenotype
boundary conditions.  In particular, the Gaussian example below does
not preserve the phenotype constraints at finite jump size; the
admissible domain and boundary convention remain those specified in
Section~\ref{sec: The density model}.

Let \(\varepsilon_{\rm s}>0\) denote the jump scale, distinct from
the relaxation parameter \(\varepsilon_p>0\), which is held fixed here.
For the auxiliary phenotype evolution, let
\(\rho_{\varepsilon_{\rm s}}(t,r,\pp)\) denote the density.  The fields
\(u(t,r)\) and \(v(t,r)\) are prescribed throughout this calculation.
For readability, dependence on \(t,r\) is suppressed in
\(\rho_{\varepsilon_{\rm s}}\), \(\Ufield\) and \(\Phi\).
An auxiliary state \(\boldsymbol\eta\) undergoes the jump
\[
 \boldsymbol\eta\longmapsto
 \boldsymbol\eta+\varepsilon_{\rm s}\boldsymbol\zeta
\]
at rate \(1/(\varepsilon_p\varepsilon_{\rm s})\), where the conditional
probability density of \(\boldsymbol\zeta\) is
\(\Phi(\boldsymbol\eta,\boldsymbol\zeta)\geq0\).
We require, for every \(\boldsymbol\eta\in\mathbb R^3\),
\begin{equation}
\label{eq:app-prop-k-revised}
 \int_{\mathbb R^3}\Phi(\boldsymbol\eta,\boldsymbol\zeta)
 \,d\boldsymbol\zeta=1,\quad
 \int_{\mathbb R^3}\boldsymbol\zeta\,
 \Phi(\boldsymbol\eta,\boldsymbol\zeta)
 \,d\boldsymbol\zeta=\Ufield(\boldsymbol\eta),\quad
 \int_{\mathbb R^3}|\boldsymbol\zeta|^2
 \Phi(\boldsymbol\eta,\boldsymbol\zeta)
 \,d\boldsymbol\zeta<\infty.
\end{equation}
Thus the mean jump is \(\varepsilon_{\rm s}\Ufield(\boldsymbol\eta)\),
and the mean change per unit time is \(\Ufield(\boldsymbol\eta)/\varepsilon_p\).
One whole-space example satisfying these conditions is
\[
 \Phi(\boldsymbol\eta,\boldsymbol\zeta)
 =\frac{1}{(2\pi)^{3/2}}
 \exp\!\left[-\frac12
       |\boldsymbol\zeta-\Ufield(\boldsymbol\eta)|^2\right].
\]

The resulting gain--loss equation for phenotype evolution alone is
\begin{equation}
\label{eq:app-rho-s-revised}
 \partial_t\rho_{\varepsilon_{\rm s}}(\pp)
 =\frac{1}{\varepsilon_p\varepsilon_{\rm s}}\left[
 \int_{\mathbb R^3}\frac{1}{\varepsilon_{\rm s}^3}
 \Phi\!\left(\boldsymbol\eta,
       \frac{\pp-\boldsymbol\eta}{\varepsilon_{\rm s}}\right)
 \rho_{\varepsilon_{\rm s}}(\boldsymbol\eta)
 \,d\boldsymbol\eta
 -\rho_{\varepsilon_{\rm s}}(\pp)\right].
\end{equation}
The factor \(\varepsilon_{\rm s}^{-3}\) converts the density of the
scaled increment into a density of destination states in three
phenotype dimensions.  Normalization in
\eqref{eq:app-prop-k-revised} makes the integrated gain equal to the
integrated loss, so this process preserves the total population.

In the gain integral, the substitution
\(\boldsymbol\eta=\pp-\varepsilon_{\rm s}\boldsymbol\zeta\) gives
\[
 \frac{1}{\varepsilon_{\rm s}^3}\int_{\mathbb R^3}
 \Phi\!\left(\boldsymbol\eta,
       \frac{\pp-\boldsymbol\eta}{\varepsilon_{\rm s}}\right)
 \rho_{\varepsilon_{\rm s}}(\boldsymbol\eta)
 \,d\boldsymbol\eta
 =
 \int_{\mathbb R^3}
 \Phi(\pp-\varepsilon_{\rm s}\boldsymbol\zeta,\boldsymbol\zeta)
 \rho_{\varepsilon_{\rm s}}
       (\pp-\varepsilon_{\rm s}\boldsymbol\zeta)
 \,d\boldsymbol\zeta .
\]
For this formal calculation, assume that the extension of \(\Ufield\), the
auxiliary densities and \(\Phi(\cdot,\boldsymbol\zeta)\) are sufficiently
smooth, with bounds ensuring
that the integral of the absolute Taylor remainder in
\(\boldsymbol\zeta\) is \(O(\varepsilon_{\rm s}^2)\).
Expanding both the kernel and the density in their phenotype argument
gives
\[
 \Phi(\pp-\varepsilon_{\rm s}\boldsymbol\zeta,\boldsymbol\zeta)
   \rho_{\varepsilon_{\rm s}}
       (\pp-\varepsilon_{\rm s}\boldsymbol\zeta)
 =\Phi(\pp,\boldsymbol\zeta)
              \rho_{\varepsilon_{\rm s}}(\pp)
       -\varepsilon_{\rm s}\boldsymbol\zeta\cdot\nabla_{\pp}
       \bigl[\Phi(\pp,\boldsymbol\zeta)
              \rho_{\varepsilon_{\rm s}}(\pp)\bigr]
       +O(\varepsilon_{\rm s}^2).
\]
The first-moment condition then yields
\[
 \int_{\mathbb R^3}
 \boldsymbol\zeta\cdot\nabla_{\pp}
       \bigl[\Phi(\pp,\boldsymbol\zeta)
              \rho_{\varepsilon_{\rm s}}(\pp)\bigr]
 \,d\boldsymbol\zeta
 =\nabla_{\pp}\cdot
 \left[\rho_{\varepsilon_{\rm s}}(\pp)
       \int_{\mathbb R^3}\boldsymbol\zeta\,
              \Phi(\pp,\boldsymbol\zeta)\,d\boldsymbol\zeta\right]
 =\nabla_{\pp}\cdot(\rho_{\varepsilon_{\rm s}}\Ufield).
\]
Consequently,
\begin{equation}
\label{eq:app-scattering-expansion}
 \partial_t\rho_{\varepsilon_{\rm s}}
 =-\frac{1}{\varepsilon_p}
       \nabla_{\pp}\cdot(\rho_{\varepsilon_{\rm s}}\Ufield)
       +O\!\left(\frac{\varepsilon_{\rm s}}{\varepsilon_p}\right).
\end{equation}
For fixed \(\varepsilon_p>0\), the formal limit
\(\varepsilon_{\rm s}\to0\) therefore gives
\begin{equation}
\label{eq:app-phenotype-transport-limit}
 \partial_t\rho
 +\frac{1}{\varepsilon_p}\nabla_{\pp}\cdot(\rho \Ufield)=0.
\end{equation}
Its characteristics satisfy
\[
 \varepsilon_p\frac{d\pp}{dt}
 =\Ufield\bigl(\pp;u(t,r),v(t,r)\bigr),
\]
as in \eqref{eqn:celldynamics-model}.
At this hyperbolic scale, the second-order jump contribution is of
order \(\varepsilon_{\rm s}/\varepsilon_p\) and vanishes, so no
phenotype diffusion remains.  This construction follows the scattering
framework in \cite[Sections~9.3 and~9.5]{perthame2015parabolic}.
The small-jump limit taken here is distinct from the subsequent
fast-relaxation approximation \(\varepsilon_p\to0\) in
Section~\ref{sec:Model reduction}.

\section{Numerical discretization of the phenotype model and the reduced model}
\label{app:numerical discretization}
\subsection{Discretization of the phenotype model}
\label{app:Discretization of the phenotype model}
We discretize the radial full model under the settings of
Section~\ref{sec:Settings of the phenotype model and its reduced model}.
The numerical phenotype domain is the finite box
\(\mathcal B=[0,5]\times[0,5]\times[0,30]\), distinct from the
phenotype domain \(\mathcal P\) of the continuous model.  We retain the
notation \(\pp=(x,y,z)\) and \(\Ufield(\pp;u,v)\) introduced in
\eqref{eqn:celldynamics-model}.  The computed total density is
\begin{equation}
 N(t,r)=\int_{\mathcal B}\rho(t,r,\pp)\,d\pp.
 \label{eq:app-n}
\end{equation}
With \(q=0\), the equations to be discretized are
\begin{align}
 \partial_t\rho+\varepsilon_p^{-1}\nabla_{\pp}\!\cdot(\Ufield\rho)
 &=
 \alpha_1\Delta_r\rho
 -\frac{1}{r}\partial_r(r\sigma(z)\rho\partial_r u)
 \notag\\
 &\quad+[h_1(x)+h_2(x,u)-\kappa N]\rho,
 \label{eq:app-rho}\\
 \tau\partial_t u
 &=
 \alpha_2\Delta_r u-\xi_1u
 -\eta_1\overline h(u)
 \int_{\mathcal B}h_0(x)\rho\,d\pp,
 \label{eq:app-u}\\
 \tau\partial_t v
 &=
 \alpha_3\Delta_r v-d_1v
 +\eta_2\int_{\mathcal B}f_3(y)\rho\,d\pp
 -\eta_3k_3Nv.
 \label{eq:app-v}
\end{align}
For the parameters in Table~\ref{table:Biological parameters},
\(k^*=k_1/k_2=5\).  We write the aerobic division rate as
\begin{equation}
 h_2(x,u)=\bar h(u)h_0(x),\qquad
 h_0(x)=1-\left(\frac{x}{k^*}\right)^2,\qquad 0\leq x\leq k^*.
 \label{eq:app-q0}
\end{equation}
The remaining response functions are given in
\eqref{eq:numerical-response-functions}.  The algorithm treats
\(\varepsilon_p\) and \(\tau\) independently; the comparison in
Section~\ref{sec:Comparison of the phenotype model and its reduced model}
uses \(\varepsilon_p=\tau=\lambda\).

\subsubsection{Grids, discrete quadrature, and boundary conditions}
\label{app:phenotype-grids-boundaries}
The radial interval \([0,R]\) is partitioned into \(N_r\) uniform
cells of width \(\Delta r=R/N_r\), with faces
\(r_{i+\frac12}=i\Delta r\) for \(0\leq i\leq N_r\).
For \(1\leq i\leq N_r\), the cell centres and radial weights are
\begin{equation}
 r_i=(i-\tfrac12)\Delta r,\qquad
 V_i=\int_{r_{i-\frac12}}^{r_{i+\frac12}}r\,dr
 =\tfrac12\bigl(r_{i+\frac12}^2-r_{i-\frac12}^2\bigr),
 \label{eq:app-radial-grid}
\end{equation}
where the common angular factor \(2\pi\) is omitted.
The phenotype box has a uniform cell-centred Cartesian mesh with
\(N_x,N_y,N_z\) cells in the three directions.  We denote the centres
by \((x_a,y_b,z_c)\), the cells by \(\mathcal B_{abc}\), and their
common volume by \(\Delta p=\Delta x\Delta y\Delta z\), where
\(1\leq a\leq N_x\), \(1\leq b\leq N_y\) and
\(1\leq c\leq N_z\).
For the full--reduced comparison in Section~\ref{sec:Comparison of the phenotype model and its reduced model}, the phenotype domain
$B=[0,5]\times[0,5]\times[0,30]$ is discretized using
$N_x=N_y=12$ and $N_z=40$, with $N_r=64$ radial cells.
The maximum time step is $\Delta t_{\max}=0.02$,
with the actual step selected by \eqref{eq:app-cfl}. 
At time \(t^n\), the discrete density approximates the weighted cell average
\begin{equation}
 \rho_{abc,i}^n
 \approx
 \frac{1}{\Delta p\,V_i}
 \int_{r_{i-\frac12}}^{r_{i+\frac12}}
 \int_{\mathcal B_{abc}}
 \rho(t^n,r,\pp)\,d\pp\,r\,dr.
 \label{eq:app-rho-cell-average}
\end{equation}
Thus \(\Delta p\,V_i\rho_{abc,i}^n\) is the cell mass, up to the
omitted factor \(2\pi\).  At any substep we use the quadrature
\begin{equation}
 \langle g\rangle_i=\Delta p\sum_{a,b,c}g(x_a,y_b,z_c)\rho_{abc,i},
 \qquad N_i=\langle1\rangle_i.
 \label{eq:app-quadrature}
\end{equation}

The radial boundary conditions are those in
\eqref{eq:numerical-radial-boundaries}: symmetry at the centre,
\(u=u_B\) and \(\partial_rv=0\) at \(r=R\), and zero diffusive
cell flux with outward taxis permitted.  Their numerical fluxes are
specified below.  In phenotype space, mass transported outside
\(\mathcal B\) is discarded and recorded as boundary loss.

\subsubsection{Directional characteristic updates}

For the phenotype substep, we consider
\begin{equation}
 \partial_t\rho+\varepsilon_p^{-1}
 \nabla_{\pp}\cdot(\Ufield\rho)=0,
 \label{eq:app-phenotype-transport}
\end{equation}
with \(u,v\) fixed in each radial cell.  We split the characteristic
equations into their three coordinate directions.  Each scalar
subproblem is integrated exactly, and its transported mass is then
remapped onto the phenotype mesh by the CIC rule described below.
This avoids an explicit phenotype-transport stability restriction
proportional to \(\varepsilon_p\).

For radial cell \(i\), set
\begin{equation}
 a_{x,i}=k_2+f_1(u_i),\qquad
 x_i^*=\frac{k_1}{a_{x,i}},\qquad
 z_i^*=\frac{k_3v_i}{d_2}.
 \label{eq:app-xz-star}
\end{equation}
For \(\varepsilon_p>0\), the \(x\)- and \(z\)-direction maps over
a duration \(\delta\) are
\begin{equation}
 x\mapsto x_i^\ast+(x-x_i^\ast)
 \exp\left(-\frac{a_{x,i}\delta}{\varepsilon_p}\right),
 \qquad
 z\mapsto z_i^\ast+(z-z_i^\ast)
 \exp\left(-\frac{d_2\delta}{\varepsilon_p}\right).
 \label{eq:app-xz-map}
\end{equation}

During the \(y\)-direction substep, \(x=x_a\) and \(z=z_c\) are
held fixed.  Define its decay coefficient by
\begin{equation}
 a_{y,c,i}=f_2(z_c)+a_{x,i}.
 \label{eq:app-y-star}
\end{equation}
The corresponding map is
\begin{equation}
 y\mapsto
 \frac{x_af_2(z_c)}{a_{y,c,i}}
 +\left(y-\frac{x_af_2(z_c)}{a_{y,c,i}}\right)
 \exp\left(-\frac{a_{y,c,i}\delta}{\varepsilon_p}\right).
 \label{eq:app-y-map}
\end{equation}

Let \(\mathcal X_u^\delta\), \(\mathcal Y_u^\delta\) and
\(\mathcal Z_v^\delta\) denote the density updates obtained by applying
these directional maps and remapping immediately afterwards.
The phenotype update is
\begin{equation}
 \mathcal{P}_{u,v}^{\delta}
 =
 \mathcal{X}_{u}^{\delta/2}
 \mathcal{Z}_{v}^{\delta/2}
 \mathcal{Y}_{u}^{\delta}
 \mathcal{X}_{u}^{\delta/2}
 \mathcal{Z}_{v}^{\delta/2},
 \label{eq:app-phenotype-propagator}
\end{equation}
where operators act from right to left.  The \(x\)- and \(z\)-updates
commute, so each half-step may be implemented in either order.
In particular, before the \(y\)-update the density has already been
remapped after the first \(x,z\) half-steps.  Its coefficients are
therefore evaluated at the mesh centres \(x_a,z_c\), not at the
unremapped characteristic endpoints.

For \(\varepsilon_p=0\) and a positive substep duration, the exponential
factors are set to zero.  This gives a discrete instantaneous-relaxation
update.  Mass is still distributed among neighbouring phenotype cells,
so nonlinear phenotype integrals retain a mesh error.  At fixed mesh
size, this update is not identical to evaluating all responses at the
equilibrium phenotype in the reduced model.

\subsubsection{Conservative cloud-in-cell deposition}
The characteristic endpoints need not coincide with mesh centres.
We distribute the transported mass over the mesh by cloud-in-cell (CIC) deposition
\cite{birdsall1969clouds}.  For the \(x\)-update in radial cell \(i\),
let \(X_{a,i}\) be the endpoint of the source centre \(x_a\), and let
\(W_{\ell a}^{x,i}\) be the fraction of its mass assigned to the target
centre \(x_\ell\).  If \(x_\ell\leq X_{a,i}\leq x_{\ell+1}\),
the only nonzero weights are
\begin{equation}
 W_{\ell a}^{x,i}=\frac{x_{\ell+1}-X_{a,i}}{\Delta x},\qquad
 W_{\ell+1,a}^{x,i}=\frac{X_{a,i}-x_\ell}{\Delta x}.
 \label{eq:app-cic}
\end{equation}
These weights satisfy
\begin{equation}
 \sum_\ell W_{\ell a}^{x,i}=1,\qquad
 \sum_\ell x_\ell W_{\ell a}^{x,i}=X_{a,i},
 \label{eq:app-cic-matrix}
\end{equation}
so interior deposition preserves both mass and the first phenotype
moment.  An endpoint between a boundary face and the nearest centre
is assigned entirely to that boundary cell; this preserves mass but
not, in general, the first moment.  An endpoint outside the phenotype
box is discarded.

If \(\rho^{\mathrm{old}}\) is the density before this remapping,
the updated density is
\begin{equation}
 \rho^{x}_{\ell bc,i}
 =
 \sum_a W_{\ell a}^{x,i}\rho^{\mathrm{old}}_{abc,i},
 \label{eq:app-cic-density-update}
\end{equation}
with the same construction applied in the other directions.
All weights are nonnegative. Their sum is one for retained endpoints and zero for discarded endpoints. The remap preserves nonnegativity and conserves the mass of retained endpoints in each radial cell. The diagnostic for loss through the boundary of \(B\) uses unweighted sums of the discarded densities and was zero in all runs of Section 3.2.

\subsubsection{Radial finite-volume transport}

The radial transport step keeps phenotype fixed and uses the oxygen
field at the beginning of the time step.  For phenotype level \(z_c\),
the face velocity is
\begin{equation}
 b_{c,i+\frac12}=\sigma(z_c)(\partial_r u)_{i+\frac12}.
 \label{eq:app-bface}
\end{equation}
At interior faces we use
\((\partial_ru)_{i+\frac12}=(u_{i+1}^n-u_i^n)/\Delta r\).
At the centre, \(b_{c,\frac12}=0\); at the outer face, the Dirichlet
condition gives
\begin{equation}
 (\partial_r u)_{N_r+\frac12}
 \approx
 \frac{2(u_B-u_{N_r}^n)}{\Delta r}.
 \label{eq:app-outer-oxygen-gradient}
\end{equation}

Let \(\rho^{(1)}\) be the density after the first phenotype half-step.
Writing \(b^+=\max(b,0)\) and \(b^-=\min(b,0)\), we combine upwind
taxis with centred diffusion in the interior flux
\begin{equation}
 \begin{aligned}
 F_{abc,i+\frac12}
 &=b_{c,i+\frac12}^+\rho^{(1)}_{abc,i}
 +b_{c,i+\frac12}^-\rho^{(1)}_{abc,i+1}
 \\
 &\quad-\alpha_1\frac{\rho^{(1)}_{abc,i+1}-\rho^{(1)}_{abc,i}}{\Delta r},
 \end{aligned}
 \label{eq:app-flux}
\end{equation}
for \(1\leq i<N_r\).  A forward-Euler step then gives
\begin{equation}
 \rho^{(2)}_{abc,i}
 =
 \rho^{(1)}_{abc,i}
 -\Delta t\frac{
 r_{i+\frac12}F_{abc,i+\frac12}
 -r_{i-\frac12}F_{abc,i-\frac12}
 }{V_i}.
 \label{eq:app-transport}
\end{equation}
The factor \(V_i\) accounts for the radial measure.  Symmetry imposes
\begin{equation}
 F_{abc,\frac12}=0.
 \label{eq:app-origin-flux}
\end{equation}
At the outer boundary, the implemented outflow flux is
\begin{equation}
 F_{abc,N_r+\frac12}
 =
 b_{c,N_r+\frac12}^+\rho^{(1)}_{abc,N_r}.
 \label{eq:app-outflow}
\end{equation}
Thus no cell influx or diffusive boundary flux is introduced.

To ensure nonnegativity of this explicit update, define the outgoing
coefficient for \(1\leq i<N_r\) by
\begin{equation}
 \nu_{c,i}
 =
 \frac{r_{i+\frac12}}{V_i}
 \left[
 (b_{c,i+\frac12})^+
 +\frac{\alpha_1}{\Delta r}
 \right]
 +\frac{r_{i-\frac12}}{V_i}
 \left[
 (-b_{c,i-\frac12})^+
 +\frac{\alpha_1}{\Delta r}
 \right].
 \label{eq:app-rate}
\end{equation}
The term involving \(r_{\frac12}=0\) vanishes in the first cell.
For the final cell, the coefficient is instead
\begin{equation}
 \nu_{c,N_r}
 =\frac{r_{N_r-\frac12}}{V_{N_r}}
 \left[(-b_{c,N_r-\frac12})^++\frac{\alpha_1}{\Delta r}\right]
 +\frac{R}{V_{N_r}}b_{c,N_r+\frac12}^+.
 \label{eq:app-boundary-rate}
\end{equation}
There is no outer-face diffusion contribution.
The time step is chosen as
\begin{equation}
 \Delta t
 =
 \min\left\{
 \Delta t_{\max},
 \frac{0.72}{\max_{c,i}\nu_{c,i}}
 \right\}.
 \label{eq:app-cfl}
\end{equation}
Steps are shortened when necessary to reach the next snapshot, diagnostic or final time.

\subsubsection{Positive reaction splitting}
After transport, we advance proliferation and death with \(u=u^n\)
fixed.  Set \(g_{a,i}=h_1(x_a)+h_2(x_a,u_i^n)\).
We first integrate proliferation and then density-dependent death:
\begin{equation}
 \begin{aligned}
 \widetilde\rho_{abc,i}
 &=e^{g_{a,i}\Delta t}\rho^{(2)}_{abc,i},
 &\widetilde N_i&=\Delta p\sum_{a,b,c}\widetilde\rho_{abc,i},\\
 \rho^{(3)}_{abc,i}
 &=\frac{\widetilde\rho_{abc,i}}{1+\kappa\widetilde N_i\Delta t}.
 \end{aligned}
 \label{eq:app-reaction}
\end{equation}
Each of these two reaction subproblems is solved exactly and preserves
nonnegativity for every \(\Delta t>0\).  Their sequential composition
approximates the combined reaction.

\subsubsection{Implicit environmental update}

The environmental fields use the same radial mesh.  For \(w=u,v\),
the discrete values approximate
\begin{equation}
 w_i^n=\frac{1}{V_i}
 \int_{r_{i-\frac12}}^{r_{i+\frac12}}w(t^n,r)\,r\,dr.
 \label{eq:app-environment-cell-averages}
\end{equation}
During the environmental update, the density is fixed at
\(\rho^{(3)}\).  Using the quadrature \eqref{eq:app-quadrature}, we
compute
\begin{equation}
 \langle h_0\rangle_i
 =\Delta p\sum_{a,b,c}h_0(x_a)\rho^{(3)}_{abc,i},\qquad
 \langle f_3\rangle_i
 =\Delta p\sum_{a,b,c}f_3(y_b)\rho^{(3)}_{abc,i},
 \label{eq:app-environment-moments}
\end{equation}
and \(N_i=\Delta p\sum_{a,b,c}\rho^{(3)}_{abc,i}\).
The first integral determines oxygen consumption, the second EGF
secretion, and \(N_i\) determines receptor-mediated uptake.
In the matrix equations below, \(u,v,N\) and \(\langle g\rangle\)
denote vectors of radial cell values; functions act componentwise,
\(I\) is the identity matrix, and \(\odot\) denotes componentwise
multiplication.

Let \(L_2,L_3\) be the tridiagonal finite-volume matrices for
\(-\alpha_2\Delta_r,-\alpha_3\Delta_r\), including the boundary
conditions.  The inhomogeneous boundary data contribute
\begin{equation}
 \left(s_u^{\mathrm{bc}}\right)_i
 =
 \begin{cases}
 0, & 1\leq i<N_r,\\[1mm]
 \displaystyle
 \frac{\alpha_2 r_{N_r+\frac12}}
 {V_{N_r}(\Delta r/2)}\,u_B,
 & i=N_r,
 \end{cases}
 \qquad
 s_v^{\mathrm{bc}}=\bm{0}.
 \label{eq:app-boundary-contributions}
\end{equation}
Here \(s_u^{\mathrm{bc}}\) comes from \(u(R,t)=u_B\); the homogeneous
EGF no-flux condition contributes no right-hand-side term.  

Backward Euler discretization of the oxygen equation gives the nonlinear system
\begin{equation}
 \left(
 \frac{\tau}{\Delta t}I+L_2+\xi_1I
 \right)u^{n+1}
 +\eta_1\langle h_0\rangle\odot\bar h\left(u^{n+1}\right)
 =
 s_u^{\mathrm{bc}}
 +\frac{\tau}{\Delta t}u^n.
 \label{eq:app-oxygen}
\end{equation}
We solve this system by damped Newton iteration.  Since the phenotype
integral is fixed and the nonlinearity is local in \(u\), its Jacobian
remains tridiagonal:
\begin{equation}
 J_u
 =
 \frac{\tau}{\Delta t}I+L_2+\xi_1I
 +\eta_1\operatorname{diag}
 \left(
 \langle h_0\rangle\odot\bar h'(u)
 \right).
 \label{eq:app-oxygen-jacobian}
\end{equation}

The EGF update is linear because \(N\) and \(\langle f_3\rangle\)
are fixed at this substep:
\begin{equation}
 \left[
 \frac{\tau}{\Delta t}I
 +L_3
 +d_1I
 +\eta_3k_3\operatorname{diag}(N)
 \right]v^{n+1}
 =
 \eta_2\langle f_3\rangle
 +\frac{\tau}{\Delta t}v^n.
 \label{eq:app-egf}
\end{equation}

All tridiagonal systems are solved by the Thomas algorithm.
In the implementation, Newton iteration stops when the maximum-norm
residual of \eqref{eq:app-oxygen}, divided by \(1+\|u\|_\infty\),
is at most \(2\times10^{-10}\), with a limit of 30 iterations.
For \(\tau=0\), the terms \(\tau/\Delta t\) vanish and the same
updates solve the discrete elliptic problems with the current phenotype
integrals.  Thus the environmental step imposes no explicit stability
restriction proportional to \(\tau\).

\subsubsection{Operator splitting}
Let \(\mathcal T_u^{\Delta t}\), \(\mathcal G_u^{\Delta t}\) and
\(\mathcal E_\tau^{\Delta t}\) denote the radial transport, reaction
and environmental updates defined above.  Together with the phenotype
update \(\mathcal P_{u,v}^\delta\), one step from \(t^n\) to
\(t^{n+1}=t^n+\Delta t\) is
\begin{align}
 \rho^{(1)}&=\mathcal P_{u^n,v^n}^{\Delta t/2}(\rho^n),\\
 \rho^{(2)}&=\mathcal T_{u^n}^{\Delta t}(\rho^{(1)}),\\
 \rho^{(3)}&=\mathcal G_{u^n}^{\Delta t}(\rho^{(2)}),\\
 (u^{n+1},v^{n+1})&=\mathcal E_\tau^{\Delta t}(\rho^{(3)},u^n,v^n),\\
 \rho^{n+1}&=\mathcal P_{u^{n+1},v^{n+1}}^{\Delta t/2}(\rho^{(3)}).
 \label{eq:app-full-step}
\end{align}
The final phenotype half-step uses the updated environmental fields.
The full scheme is first order in time. It uses forward Euler for radial transport, sequential splitting for the reaction terms, and backward Euler for the environmental fields. We check the discrete mass balance, accounting for losses at the phenotype boundary, and monitor the residuals of the environmental solves. We also record the minimum solution values to check nonnegativity.

\subsection{Discretization of the reduced model}
\label{sec:Discretization of the reduced model}
We solve the reduced system \eqref{eqn: reduced density model} on the
radial mesh of Section~\ref{app:phenotype-grids-boundaries}, using the
same boundary conditions as the full model.  In the model comparison,
the initial total density and environmental fields are also matched,
as described in Section~\ref{app:initial-data}.  These common settings
allow a direct comparison of the two models.
For the mechanism tests in Section~\ref{sec:experiments} and the
initial-size comparison in Appendix~\ref{sec:size-dependent-redistribution},
we use
\(N_r=640\) and \(\Delta t_{\max}=0.0025\), with the time step chosen
by \eqref{eq:app-cfl}.

Starting from \((N^n,u^n,v^n)\), each time step updates cell transport
and reaction, then solves the quasi-steady oxygen and EGF equations.
The phenotype values are evaluated from the current environmental
fields rather than advanced on a phenotype mesh.  In radial cell
\(i\), they are
\begin{equation}
 \begin{aligned}
 x_i^*&=\frac{k_1}{k_2+f_1(u_i)},
 &z_i^*&=\frac{k_3v_i}{d_2},\\
 y_i^*&=\frac{x_i^*f_2(z_i^*)}{f_2(z_i^*)+k_2+f_1(u_i)},
 \end{aligned}
 \label{eq:app-reduced-selected-phenotype}
\end{equation}
with \(u_i,v_i\geq0\).  The choice of a solution of the nonlinear
EGF equation is specified below.

For the transport step, we evaluate the EGF concentration at an
interior face by averaging its two neighbouring cell values.  The
corresponding phenotype and taxis velocity are
\begin{equation}
 \begin{aligned}
 v_{i+\frac12}^n&=\frac{v_i^n+v_{i+1}^n}{2},
 &z_{i+\frac12}^{*,n}&=\frac{k_3v_{i+\frac12}^n}{d_2},\\
 b_{i+\frac12}^n
 &=\sigma\!\left(z_{i+\frac12}^{*,n}\right)
 \frac{u_{i+1}^n-u_i^n}{\Delta r},
 \end{aligned}
 \label{eq:app-reduced-face-velocity}
\end{equation}
for \(1\leq i<N_r\).  At \(r=R\), the EGF no-flux condition gives
\(v_{N_r+\frac12}^n=v_{N_r}^n\); this value is used to evaluate
\(z^*\) and \(\sigma(z^*)\) at the boundary face.  The oxygen
gradient is computed from \(u_B\) over the half-cell distance, as
in \eqref{eq:app-outer-oxygen-gradient}.
With the sign convention of \eqref{eq:app-flux},
the interior cell flux is
\begin{equation}
 F_{i+\frac12}^n
 =
 \left(b_{i+\frac12}^n\right)^+N_i^n
 +
 \left(b_{i+\frac12}^n\right)^-N_{i+1}^n
 -
 \alpha_1\frac{N_{i+1}^n-N_i^n}{\Delta r},
 \label{eq:app-reduced-flux}
\end{equation}
and the transport update is
\begin{equation}
 \widehat N_i
 =
 N_i^n
 -
 \Delta t
 \frac{
 r_{i+\frac12}F_{i+\frac12}^n
 -
 r_{i-\frac12}F_{i-\frac12}^n
 }{V_i}.
 \label{eq:app-reduced-transport}
\end{equation}
At the centre, \(F_{\frac12}^n=0\); at the outer boundary,
\(F_{N_r+\frac12}^n=(b_{N_r+\frac12}^n)^+N_{N_r}^n\).
The positivity CFL rule \eqref{eq:app-cfl} is used with the outgoing
coefficients \eqref{eq:app-rate} and \eqref{eq:app-boundary-rate},
omitting the phenotype index \(c\) and using the reduced-model face
velocities above.

For the reaction step, set
\(g_i^n=h_1(x_i^{*,n})+h_2(x_i^{*,n},u_i^n)\).
Starting from \(\widehat N_i\), we integrate
\begin{equation}
 \frac{\mathrm{d}N_i}{\mathrm{d}t}
 =
 g_i^nN_i-\kappa N_i^2,
 \label{eq:app-reduced-logistic-ode}
\end{equation}
over a duration \(\Delta t\), keeping \(g_i^n\) fixed.  The exact
update, including its continuous limit at \(g_i^n=0\), is
\begin{equation}
 N_i^{n+1}
 =\begin{cases}
 \displaystyle
 \frac{g_i^n\widehat N_i e^{g_i^n\Delta t}}
 {g_i^n+\kappa\widehat N_i(e^{g_i^n\Delta t}-1)},
 & g_i^n>0,\\[2mm]
 \displaystyle
 \frac{\widehat N_i}{1+\kappa\widehat N_i\Delta t},
 & g_i^n=0.
 \end{cases}
 \label{eq:app-reduced-logistic-step}
\end{equation}
In the reaction-free control of Section~\ref{sec:mitomycin-control},
both growth and death are removed, so \(g_i^n=\kappa=0\) and
\(N_i^{n+1}=\widehat N_i\).

With \(N^{n+1}\) fixed, we next solve for oxygen.  We retain the
matrices and boundary vectors of
Section~\ref{app:Discretization of the phenotype model} and define
the composite consumption rate
\begin{equation}
 H_2(u)
 :=h_2(x^*(u),u)=\bar h(u)h_0(x^*(u)).
 \label{eq:app-reduced-oxygen-uptake}
\end{equation}
The discrete oxygen equation is
\begin{equation}
 \left(L_2+\xi_1I\right)u^{n+1}
 +
 \eta_1N^{n+1}\odot H_2\left(u^{n+1}\right)
 =
 s_u^{\mathrm{bc}}.
 \label{eq:app-reduced-oxygen}
\end{equation}
The vector \(s_u^{\mathrm{bc}}\) represents the prescribed value
\(u(R,t)=u_B\), as in \eqref{eq:app-boundary-contributions}.
Unlike the full-model update, this equation does not hold the
phenotype contribution fixed: \(x^*(u)\) changes with the oxygen
iterate.  We therefore include both terms in
\begin{equation}
 \begin{aligned}
 H_2'(u)
 &=\bar h'(u)h_0(x^*(u))
   +\bar h(u)h_0'(x^*(u))(x^*)'(u),\\
 (x^*)'(u)&=-\frac{k_1f_1'(u)}{(k_2+f_1(u))^2}.
 \end{aligned}
 \label{eq:app-reduced-uptake-derivative}
\end{equation}
The oxygen Newton matrix is thus
\begin{equation}
 J_u=L_2+\xi_1I
     +\eta_1\operatorname{diag}\!\left(N^{n+1}\odot H_2'(u)\right).
 \label{eq:app-reduced-oxygen-jacobian}
\end{equation}

After computing \(u^{n+1}\), we determine EGF from
\begin{equation}
 \left[
 L_3+d_1I+\eta_3k_3\operatorname{diag}(N^{n+1})
 \right]v^{n+1}
 =
 \eta_2N^{n+1}\odot
 f_3\left(
 y^\ast(u^{n+1},v^{n+1})
 \right).
 \label{eq:app-reduced-egf}
\end{equation}
This equation is also nonlinear: its secretion term depends on the
unknown \(v^{n+1}\) through \(y^*\).  Both environmental equations
are solved by damped Newton iteration, with the residual scaling and
stopping criterion stated in
Section~\ref{app:Discretization of the phenotype model}.
The line search maintains nonnegative iterates.  The EGF
Jacobian remains tridiagonal because the secretion response is local
in each radial cell.

\label{app:egf-branches}
For the numerical responses with \(n_2=n_3=2\), the equilibrium
relations imply \(f_3(y^*(u,v))=O(v^4)\) as \(v\to0\), with
\(u\) fixed. Hence the zero EGF branch is locally stable under EGF
relaxation with \(N,u\) held fixed: its linearization is
\[
 \tau\partial_t w=\alpha_3\Delta_r w-(d_1+\eta_3k_3N)w.
\]
Under homogeneous no-flux boundary conditions, the loss coefficient
is bounded below by \(d_1>0\). This fixed-\(N,u\) stability does
not imply stability of the coupled population--environment system.

The no-flux EGF problem admits \(v=0\) and may also admit positive
solutions.  To follow the solution from the preceding time level,
the Newton iteration for \(v^{n+1}\) starts from \(v^n\).
The initial solve is described in Section~\ref{app:initial-data};
different parameter cases are initialized independently.

For the \(\theta=0.1\) respiration case, Newton failure during
positive-branch continuation led to a separate run initialized on the
invariant zero branch.  We checked its final qualitative behaviour
against a calculation that retained the density history.  At the failed
step, we held \(N,u\) fixed and solved the EGF problem by monotone
fixed-point iteration, starting from the constant field
\(\max\{5,1+\eta_2\bar f_3\|N\|_\infty/d_1\}\), which bounds EGF
from above.  An auxiliary time relaxation from the same initial field,
with diffusion and loss treated implicitly, secretion explicitly, and
a relaxation step of \(0.05\), confirmed the same equilibrium.
Both iterations used the scaled residual tolerance \(2\times10^{-10}\).
The density evolution was then continued without restarting.  At
\(T=5\), both runs gave vanishing EGF and a monotone density profile.
The control factors of Section~\ref{sec:experiments} otherwise enter
the corresponding rates and fluxes without changing the radial
discretization.

\subsection{Alignment of initial data}
\label{app:initial-data}
For the comparison in
Section~\ref{sec:Comparison of the phenotype model and its reduced model},
we first prescribe the common total density at the radial cell centres:
\begin{equation}
 N_i^0
 =
 \frac12 N_{\mathrm c}
 \left[
 1-\tanh\left(
 \frac{r_i-r_0}{w_0}
 \right)
 \right].
 \label{eq:app-comparison-initial-density}
\end{equation}
The parameters \(N_{\mathrm c},r_0,w_0\) are those of
\eqref{eq:numerical-initial-density}.  With \(N=N^0\), we solve
\eqref{eq:app-reduced-oxygen} for \(u^0\) and then
\eqref{eq:app-reduced-egf} for \(v^0\).  As in
Section~\ref{sec:Settings of the phenotype model and its reduced model},
the Newton initial guesses are the constant fields \(u=u_B\) and
\(v=5\).  The converged vectors \(u^0,v^0\) initialize both models.

For the full model, we evaluate the equilibrium values
\(x_i^{*,0},y_i^{*,0},z_i^{*,0}\) from
\eqref{eq:app-reduced-selected-phenotype} at \(u_i^0,v_i^0\).
These values are the centre parameters of the initial Gaussian weights.
For \(\varepsilon_p>0\), we prescribe width scales
\((s_x,s_y,s_z)=(1,1,5)\), so the nominal standard deviations are
\(\sqrt{\varepsilon_p}(1,1,5)\).
In the \(x\)-direction, the normalized weights are
\begin{equation}
 \omega^x_{a,i}
 =
 \frac{
 \exp\left[
 -\dfrac{(x_a-x_i^{*,0})^2}{2\varepsilon_p s_x^2}
 \right]
 }{
 \displaystyle\sum_{\ell=1}^{N_x}
 \exp\left[
 -\dfrac{(x_\ell-x_i^{*,0})^2}{2\varepsilon_p s_x^2}
 \right]
 }.
 \label{eq:app-comparison-initial-weights}
\end{equation}
The weights \(\omega^y_{b,i}\) and \(\omega^z_{c,i}\) are defined
by the same formula on their respective meshes, using the centre
parameters \(y_i^{*,0},z_i^{*,0}\) and width scales \(s_y,s_z\).
Because the weights are sampled and normalized on a finite mesh,
their actual discrete means and variances need not equal the centre
parameters and nominal variances.

We retain grid centres with \(y_b\leq x_a\) and
renormalize the tensor-product weights separately in each radial cell:
\begin{equation}
 \rho^0_{abc,i}
 =\frac{N_i^0}{\Delta p}\,
 \frac{\mathbf{1}_{\{y_b\leq x_a\}}\,
 \omega^x_{a,i}\omega^y_{b,i}\omega^z_{c,i}}
 {\displaystyle\sum_{\ell,m:\,y_m\leq x_\ell}
   \omega^x_{\ell,i}\omega^y_{m,i}}.
 \label{eq:app-comparison-initial-rho}
\end{equation}
The denominator is the retained fraction of the
Gaussian weights, since the \(z\)-weights sum to one. This yields the
exact discrete marginal identity
\begin{equation}
 \Delta p\sum_{a,b,c}\rho^0_{abc,i}
 =
 N_i^0,
 \qquad 1\leq i\leq N_r.
 \label{eq:app-comparison-initial-marginal}
\end{equation}
Thus the total density, oxygen and EGF fields agree initially at every
radial cell.  The full model additionally resolves a phenotype
distribution whose width is set by \(\varepsilon_p\), whereas the
reduced model evaluates the response functions directly at the local
equilibrium phenotype.

In a sensitivity check at \(\lambda=1\), truncating the
initial weights left the density profiles nearly unchanged at the
times shown in Figure~\ref{fig:full-reduced-profiles}. With the
truncated initialization, the fraction of radially weighted cell mass
assigned to centres with \(y_b>x_a\) stayed below \(0.1\%\) after
each directional remap in all comparison runs.
\subsection{Supporting comparison: initial cluster size}
\label{sec:size-dependent-redistribution}

As a supporting test of size-dependent environmental feedback, we
consider the experiment of
\citet{singh2019targeting}, who grew cell clusters of controlled sizes in
microwells.  Small clusters remained largely non-migratory, whereas
large clusters developed hypoxia and migrated collectively out of the
wells.  Motivated by this comparison, we test whether a larger initial
cluster in the reduced model develops stronger central hypoxia and more
pronounced radial cell redistribution.

We vary the initial radius
\(R_0\in\{1.5,2,3,4,5\}\) and prescribe
\begin{equation}
  N(0,r;R_0)
  =\frac{N_{\mathrm c}}{2}
  \left[
    1-\tanh\!\left(\frac{r-R_0}{w_0}\right)
  \right],
  \label{eq:initial-size-sweep}
\end{equation}
with the same central density \(N_{\mathrm c}=8/15\) and edge width
\(w_0=0.2\) in every run.  Thus larger clusters initially contain more
cells at the same central density.
All model parameters are those of the mechanism tests in
Section~\ref{sec:experiments}, including the changes in
\eqref{eq:mechanism-reference-parameters}, and the domain and boundary conditions
are those of
Section~\ref{sec:Settings of the phenotype model and its reduced model}.
We compare the solutions at \(T=5\), varying only \(R_0\).

\begin{figure}[t]
  \centering
  \includegraphics[width=\textwidth]{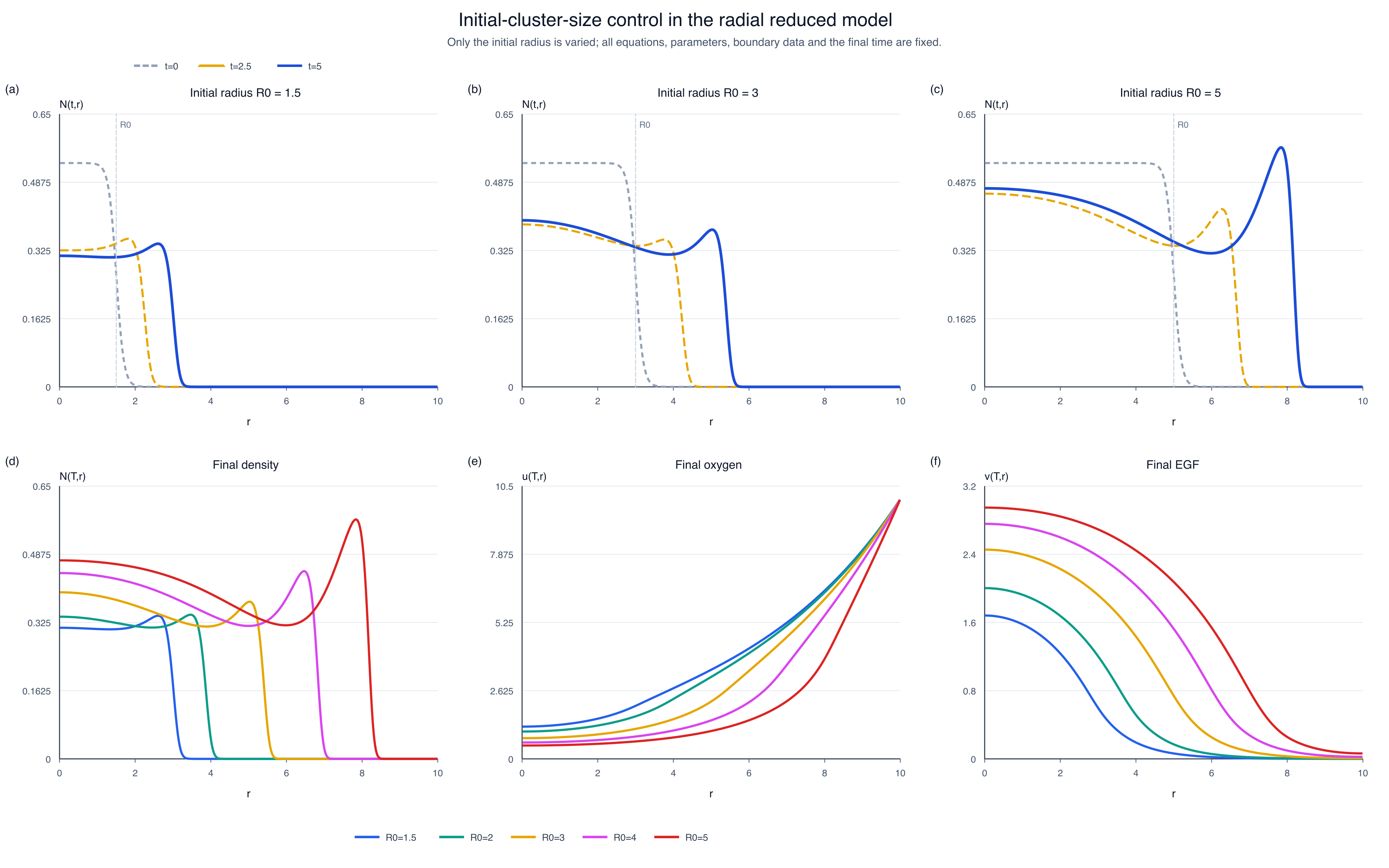}
  \caption{Effect of the initial cluster radius on the radial reduced model.
  Panels (a)--(c) show density profiles at \(t=0,2.5,5\) for
  \(R_0=1.5,3,5\), respectively; vertical dashed lines mark the initial
  radius.  Panels (d)--(f) compare the density, oxygen and EGF profiles
  at \(T=5\) for all five initial radii
  \(R_0\in\{1.5,2,3,4,5\}\).
  The initial central density, edge width, model parameters and boundary
  conditions are fixed.  Larger clusters develop stronger central
  hypoxia, higher EGF levels and a more pronounced trough--peak density
  structure.}
  \label{fig:size-dependent-redistribution}
\end{figure}

Figure~\ref{fig:size-dependent-redistribution}(a)--(c) shows the density
evolution for three representative initial radii.  All three clusters
expand outwards, but the trough--peak deformation is weak for the
smallest cluster and pronounced for the largest.  The final profiles
in panels (d)--(f) show progressively lower central oxygen and higher
EGF levels as \(R_0\) increases, together with a more distinct internal
aggregation peak.

These profiles illustrate the feedback assumed in the reduced model.  Lower oxygen increases the HIF-associated phenotype \(x^*\)
and can enhance EGF secretion through \(y^*\).  In the computed states,
the higher EGF levels give a higher activated-EGFR phenotype
\(z^*=k_3v/d_2\), and hence greater aerotactic sensitivity
\(\sigma(z^*)\).  Although \(z^*\) is highest in the interior,
the direction of migration is determined by the oxygen gradient:
the velocity \(\sigma(z^*)u_r\) is outward where \(u_r>0\), and
vanishes at the centre by radial symmetry.

The computations therefore support a qualitative link between larger
initial clusters, stronger hypoxia and more pronounced radial
redistribution. This comparison concerns that size-dependent trend,
rather than the collective movement of a whole microtumour. 

\section{Details of the travelling-wave expansion}
\label{app:travelling-wave-details}
\setcounter{figure}{0}

This appendix details the front-model simplification, the whole-line
recursion and its numerical implementation. Supporting reconstruction
results precede the local onset analysis for the step-source model.

\subsection{Derivation of the simplified front model}
\label{app:wave-model-reduction}
The approximations used in Section~\ref{subsec:hom-canonical-reduction}
start by replacing the smooth sensitivity law with
\begin{equation}
 \sigma(z)=
 \begin{cases}
  0,&z=0,\\
  \chi,&z>0,
 \end{cases}
 \qquad \chi>0.
 \label{eq:hom-sensitivity-switch}
\end{equation}
This switch retains the activation requirement while assigning the same
sensitivity to every positive receptor state.

We restrict attention to a nontrivial nonnegative EGF solution on a
connected spatial domain.  The EGF equation takes the form
\[
 -\alpha_3\Delta_rv+(d_1+\eta_3k_3N)v
 =\eta_2Nf_3(y^*)\geq0.
\]
Since \(d_1>0\), the strong maximum principle implies \(v>0\) in the
interior.  Hence \(z^*=k_3v/d_2>0\) and \(\sigma(z^*)=\chi\).
As \(x^*=k_1/(k_2+f_1(u))\) depends only on oxygen, the density and
oxygen equations now form a closed system.  The EGF equation can therefore
be omitted on this positive branch.

We further simplify the model using an extreme-hypoxia approximation to make it easier to analyse.  We choose a supplied oxygen level
\(u_B>0\) such that, with the remaining coefficients fixed,
\[
 \frac{f_1(u)}{k_2}\ll1,
 \qquad 0\leq u\leq u_B.
\]
Then \(x^*(u)\simeq k^*=k_1/k_2\) and
\(h_1(x^*)\simeq h_1(k^*):=\varphi\).  The aerobic rate in
\eqref{eqn:2consumptions} satisfies
\[
 h_2(x^*(u),u)
 =\bar h(u)\left[
 1-\left(1+\frac{f_1(u)}{k_2}\right)^{-2}
 \right],
\]
so it becomes negligible under the same approximation.  Writing
\(K:=\varphi/\kappa\), the population reaction reduces to
\[
 [h_1(x^*)+h_2(x^*,u)-\kappa N]N
 \simeq \varphi N\left(1-\frac{N}{K}\right).
\]
This is a Fisher--KPP reaction term with carrying density \(K\).
Since \(f_1(u)=O(u)\) and \(\bar h(u)=O(u)\) as \(u\to0\),
we have \(h_2(x^*(u),u)=O(u^2)\).  For bounded density and fixed
coefficients, \(\eta_1Nh_2(x^*(u),u)/(\xi_1u)=O(u)\), so cellular
oxygen consumption is negligible relative to the background oxygen
loss in this limit.

For simplicity, we consider the one-dimensional setting and let
\(s\in\mathbb R\) denote the spatial coordinate.  We obtain
\begin{subequations}
\label{eq:hom-dimensional-model}
\begin{align}
 N_t
 &=\alpha_1N_{ss}+\varphi N\left(1-\frac{N}{K}\right)
   -\chi(Nu_s)_s,
 \label{eq:hom-dimensional-density}\\
 0
 &=\alpha_2u_{ss}-\xi_1u+q(t,s).
 \label{eq:hom-dimensional-oxygen}
\end{align}
\end{subequations}
Here \(q(t,s)\) is a prescribed oxygen supply, whose form will be
specified in the travelling-wave coordinate.

To nondimensionalize both equations, choose reference scales
\(T_0,L_0>0\) and set
\begin{equation}
 \widetilde t=\frac{t}{T_0},\qquad
 \widetilde s=\frac{s}{L_0},\qquad
 \widetilde N=\frac{N}{K},\qquad
 \widetilde u=\frac{u}{u_B}.
 \label{eq:hom-scaling}
\end{equation}
The source is rescaled as
\(\widetilde q(\widetilde t,\widetilde s)
:=q(T_0\widetilde t,L_0\widetilde s)/(\xi_1u_B)\).
The resulting dimensionless parameters are
\begin{equation}
 D_N:=\frac{\alpha_1T_0}{L_0^2},\quad
 g:=\varphi T_0,\quad
 \chi_{\rm a}:=\frac{\chi u_BT_0}{L_0^2},\quad
 \lambda_{\rm ox}^2:=\frac{\alpha_2}{\xi_1L_0^2},
 \label{eq:hom-dimensionless-parameters}
\end{equation}
with \(\lambda_{\rm ox}>0\).

Substitution of \eqref{eq:hom-scaling} into
\eqref{eq:hom-dimensional-model} gives the dimensionless system
\eqref{eq:hom-dimensionless-model} at \(\varepsilon_{\mathrm a}=1\).
The additional parameter \(\varepsilon_{\mathrm a}\) varies the drift
relative to this reference sensitivity, with the other scales fixed.
For the moving step source \eqref{eq:hom-step-source}, oxygen solves
\begin{equation}
 \lambda_{\rm ox}^2u''-u+U_0H(\zeta)=0,\qquad
 u(-\infty)=0,\quad u(+\infty)=U_0.
 \label{eq:hom-oxygen-wave-equation}
\end{equation}
Continuity of \(u,u'\) at \(\zeta=0\) gives
\eqref{eq:hom-explicit-oxygen}. There is no \(cu'\) term because the
environmental equation is quasi-steady. At unit strength, the density
problem is
\begin{equation}
 D_NN''+cN'+gN(1-N)-(bN)'=0,\qquad
 N(-\infty)=1,\quad N(+\infty)=0.
 \label{eq:hom-target-wave-equation}
\end{equation}

\subsection{Whole-line recursion and local convergence}
\label{app:wave-recursion-proof}

This subsection proves Proposition~\ref{prop:hom-local-convergence}.
Under the stated drift decay condition, the aim is to show that the
recursive expansion \eqref{eq:hom-series} converges for sufficiently
small aerotactic strength, and that its sum is the locally unique
travelling front near \(W_0\) with the prescribed density level
\eqref{eq:hom-phase-condition}. We also show that this front is
strictly decreasing for sufficiently small real \(\varepsilon_{\mathrm a}\).
We first treat the speed at which the Fisher--KPP front is explicit
and then explain how the estimates extend to other fixed speeds.

The proof proceeds through three lemmas. The first constructs and
bounds the Green operator on the whole line. The second controls the
forcings generated by the recursion, and the third bounds the
resulting sequence of norms by a convergent scalar series. We use
these estimates to sum the recursion and recover the nonlinear wave
equation, then compare the slope of the resulting front with that
of \(W_0\).

Let \(W_0\) be the explicit Fisher--KPP front \eqref{eq:hom-leading-wave}
at speed \(c=5D_N\omega_F\), where
\(\omega_F=\sqrt{g/(6D_N)}\) as in \eqref{eq:hom-az-speed}. Its constant
\(C_\phi=(N_\phi^{-1/2}-1)e^{-\omega_F\zeta_\phi}\) fixes the level
\(W_0(\zeta_\phi)=N_\phi\) prescribed in \eqref{eq:hom-phase-condition}.
Differentiating the profile gives
\begin{equation}
 W_0'(\zeta)
 =-\frac{2\omega_FC_\phi e^{\omega_F\zeta}}
 {(1+C_\phi e^{\omega_F\zeta})^3}<0.
 \label{eq:hom-leading-derivative}
\end{equation}
We use the weighted space \(X\) with norm \eqref{eq:hom-convergence-norm}.
The explicit derivative \eqref{eq:hom-leading-derivative} gives
\(|W_0'|+|W_0''|\leq C\psi_X\). The space for the forcing has stronger
decay. Under \eqref{eq:hom-localization-condition}, take
\[
 0<\delta<\min\{\lambda_{\rm ox}^{-1}-\omega_F,\omega_F\},
\]
and let \(Y\) be the weighted \(L^\infty\) space with norm
\[
 \|f\|_Y=\max\left\{
 \operatorname*{ess\,sup}_{\zeta\leq0}e^{-(\omega_F+\delta)\zeta}|f(\zeta)|,\,
 \operatorname*{ess\,sup}_{\zeta\geq0}e^{(3\omega_F+\delta)\zeta}|f(\zeta)|
 \right\}.
\]

\begin{lemma}[The whole-line Green operator]\label{lem:hom-green-operator}
For each \(f\in Y\), the equation \(\mathcal Lh=f\) has a unique
solution \(h\in X\) with locally absolutely continuous derivative,
where the equation is understood almost everywhere. The solution operator
\(\mathcal G:Y\to X\) is given by
\[
 (\mathcal G f)(\zeta)
 :=\frac{W_0'(\zeta)}{D_N}
 \int_{\zeta_\phi}^{\zeta}\!\int_{-\infty}^{s}
 \frac{e^{c(\eta-s)/D_N}W_0'(\eta)f(\eta)}
 {[W_0'(s)]^2}\,\mathrm d\eta\,\mathrm ds
\]
and satisfies \(\|\mathcal G f\|_X\leq C\|f\|_Y\).
\end{lemma}

\begin{proof}
Suppose \(h\) solves the linear problem in the stated class.
Differentiating the zero-aerotaxis wave equation
\eqref{eq:hom-wave-equation} yields \(\mathcal LW_0'=0\), so the
product rule for \(\mathcal L\) in \eqref{eq:hom-linearized-operator}
gives
\[
 \mathcal Lh
 =D_NW_0'\left(\frac{h}{W_0'}\right)''
  +(2D_NW_0''+cW_0')\left(\frac{h}{W_0'}\right)'.
\]
Multiplying by \(e^{c\zeta/D_N}W_0'/D_N\) puts the equation in
divergence form:
\begin{equation}
 \left[
 e^{c\zeta/D_N}[W_0'(\zeta)]^2
 \left(\frac{h}{W_0'}\right)'(\zeta)
 \right]'
 =\frac{e^{c\zeta/D_N}}{D_N}
 W_0'(\zeta)f(\zeta).
 \label{eq:hom-reduction-identity}
\end{equation}
The boundary term at the left end vanishes. Indeed, for \(\zeta\leq0\),
\[
 \left|e^{c\zeta/D_N}[W_0'(\zeta)]^2
         \left(\frac{h}{W_0'}\right)'(\zeta)\right|
 =e^{c\zeta/D_N}|W_0'h'-W_0''h|
 \leq C\|h\|_X e^{7\omega_F\zeta}.
\]
Integrating \eqref{eq:hom-reduction-identity} from \(-\infty\) therefore
gives
\begin{equation}
 \left(\frac{h}{W_0'}\right)'(\zeta)
 =\frac{\displaystyle\int_{-\infty}^{\zeta}
 e^{c\eta/D_N}W_0'(\eta)f(\eta)\,\mathrm d\eta}
 {D_Ne^{c\zeta/D_N}[W_0'(\zeta)]^2}.
 \label{eq:hom-once-integrated-recursion}
\end{equation}
The second integration uses the fixed-level condition
\(h(\zeta_\phi)=0\) in \eqref{eq:hom-coefficient-conditions}:
\[
 \frac{h(\zeta)}{W_0'(\zeta)}
 =\int_{\zeta_\phi}^{\zeta}\left(\frac{h}{W_0'}\right)'(s)\,\mathrm ds.
\]

These two integrations determine \(h\). To check that the formula
defines a solution in \(X\), set \(h=\mathcal G f\) and estimate the
quotient derivative. On the right, \(e^{c\zeta/D_N}W_0'(\zeta)\)
grows in magnitude like \(e^{3\omega_F\zeta}\); the right weight in
\(Y\) leaves an integrable factor \(e^{-\delta\zeta}\) in the numerator
of \eqref{eq:hom-once-integrated-recursion}. Together with the left
weight, this yields
\[
 \begin{aligned}
 \left|\left(\frac{h}{W_0'}\right)'(\zeta)\right|
 &\leq C\|f\|_Y e^{-7\omega_F\zeta}
   \int_{-\infty}^{\zeta}e^{(7\omega_F+\delta)\eta}\,\mathrm d\eta
 \leq C\|f\|_Y e^{\delta\zeta}, &&\zeta\leq0,\\
 \left|\left(\frac{h}{W_0'}\right)'(\zeta)\right|
 &\leq C\|f\|_Y e^{-\omega_F\zeta}
   \left(1+\int_0^{\zeta}e^{-\delta\eta}\,\mathrm d\eta\right)
 \leq C\|f\|_Y e^{-\omega_F\zeta}, &&\zeta>0.
 \end{aligned}
\]
The constant term in the right-hand estimate bounds the integral over
the negative half-line. The second integration and
\(|W_0'|+|W_0''|\leq C\psi_X\) then give
\begin{equation}
 \begin{aligned}
 \left\|\frac{h}{W_0'}\right\|_{L^\infty}
 &\leq\left\|\left(\frac{h}{W_0'}\right)'\right\|_{L^1},\\
 \|\mathcal G f\|_X
 &\leq C\left(\left\|\frac{h}{W_0'}\right\|_{L^\infty}
 +\left\|\left(\frac{h}{W_0'}\right)'\right\|_{L^\infty}\right)
 \leq C\|f\|_Y.
 \end{aligned}
 \label{eq:hom-green-bound}
\end{equation}
The outer integral fixes \(h(\zeta_\phi)=0\); decay at both ends
follows from \eqref{eq:hom-green-bound}, without imposing an additional
condition at \(+\infty\). The numerator in
\eqref{eq:hom-once-integrated-recursion} is locally absolutely
continuous and its denominator is smooth and nonzero, so \(h'\) is
locally absolutely continuous. Differentiation gives
\(\mathcal L(\mathcal G f)=f\) almost everywhere. Conversely, any
\(h\in X\) with locally absolutely continuous derivative and
\(\mathcal Lh\in Y\) is determined by the same two integrations with
\(f=\mathcal Lh\), so \(\mathcal G(\mathcal Lh)=h\). These identities
give the inverse relation on the stated class.
\end{proof}

The next estimate ensures that each step of \eqref{eq:hom-recursion}
produces a forcing to which the Green operator can be applied.

\begin{lemma}[Forcing estimates]\label{lem:hom-forcing-estimates}
Let \(b\) be the reference drift from \eqref{eq:hom-drift},
\[
 b(\zeta)=\chi_{\rm a}u'(\zeta)
 =\frac{\chi_{\rm a}U_0}{2\lambda_{\rm ox}}e^{-|\zeta|/\lambda_{\rm ox}}.
\]
For \(h,\widetilde h\in X\), there is a constant \(C\) independent of
\(h,\widetilde h\) such that
\[
 \|(bW_0)'\|_Y\leq C,\qquad
 \|(bh)'\|_Y\leq C\|h\|_X,\qquad
 \|h\widetilde h\|_Y\leq C\|h\|_X\|\widetilde h\|_X.
\]
\end{lemma}

\begin{proof}
Since \(b\) is continuous at \(\zeta=0\), its piecewise derivative
also represents its weak derivative. Both \(b\) and \(b'\) are bounded
in magnitude by \(C e^{-|\zeta|/\lambda_{\rm ox}}\). The product rule
then gives, almost everywhere,
\[
 \begin{aligned}
 |(bW_0)'| &\leq C e^{-|\zeta|/\lambda_{\rm ox}}(|W_0|+|W_0'|),\\
 |(bh)'| &\leq C e^{-|\zeta|/\lambda_{\rm ox}}\psi_X\|h\|_X,\\
 |h\widetilde h| &\leq \psi_X^2\|h\|_X\|\widetilde h\|_X.
 \end{aligned}
\]
Since \(W_0\) is bounded on the left and \(W_0=O(e^{-2\omega_F\zeta})\)
on the right by \eqref{eq:hom-leading-wave}, the rates required by
the \(Y\) norm follow from
\[
 \begin{aligned}
 \omega_F+\delta &< \min\{\lambda_{\rm ox}^{-1},2\omega_F\},\\
 3\omega_F+\delta
 &< \min\{2\omega_F+\lambda_{\rm ox}^{-1},4\omega_F\}.
 \end{aligned}
\]
Taking the weighted essential suprema proves the three bounds.
\end{proof}

The scalar estimate below isolates the effect of the quadratic
convolution in the recursion.

\begin{lemma}[Scalar majorant]\label{lem:hom-scalar-majorant}
Let \(C>0\) and let \(a_n\geq0\) satisfy
\[
 a_1\leq C,\qquad
 a_n\leq C\left(a_{n-1}+\sum_{j=1}^{n-1}a_ja_{n-j}\right),
 \qquad n\geq2.
\]
There is a power series \(m(t)=\sum_{n\geq1}m_nt^n\), analytic near
\(t=0\), with \(m_n\geq a_n\) for every \(n\).
\end{lemma}

\begin{proof}
Define a nonnegative sequence by the corresponding scalar recursion
with equality:
\[
 m_1=C,\qquad
 m_n=C\left(m_{n-1}+\sum_{j=1}^{n-1}m_jm_{n-j}\right),\qquad n\geq2.
\]
Induction gives \(a_n\leq m_n\) for every \(n\). For now, regard
\(m(t)=\sum_{n\geq1}m_nt^n\) as a formal power series; convergence
is not yet assumed. Multiplying the recursion by \(t^n\) and summing
over \(n\geq2\) gives
\[
 \begin{aligned}
 m(t)-Ct
 &=C\sum_{n\geq2}m_{n-1}t^n
   +C\sum_{n\geq2}\sum_{j=1}^{n-1}m_jm_{n-j}t^n\\
 &=Ct\sum_{k\geq1}m_kt^k
   +C\sum_{j,k\geq1}m_jm_kt^{j+k}\\
 &=Ct\,m(t)+C\,m(t)^2.
 \end{aligned}
\]
Here the shift \(k=n-1\) gives the first sum, while \(k=n-j\)
rewrites the second as the Cauchy product. Thus \(m=C(t+tm+m^2)\),
with \(m(0)=0\). The quadratic formula gives a candidate solution
with value zero at \(t=0\):
\[
 \widehat m(t)=\frac{1-Ct-\sqrt{(1-Ct)^2-4C^2t}}{2C}.
\]
The radicand is \(1+O(t)\), so the Taylor expansion of the square
root about \(1\) gives analyticity of \(\widehat m\) near zero.
Since \(\widehat m(0)=0\), comparing powers of \(t\) in
\(\widehat m=C(t+t\widehat m+\widehat m^2)\) gives the same recurrence
as for \(m_n\). This recurrence determines each coefficient from
lower orders, so \(m(t)\) is the Taylor series of \(\widehat m(t)\)
and converges near zero.
\end{proof}

We now use these lemmas to prove Proposition~\ref{prop:hom-local-convergence}.

\begin{proof}[Proof of Proposition~\ref{prop:hom-local-convergence}]
\leavevmode\par\nopagebreak
\noindent\emph{Convergence and local uniqueness.}
Lemmas~\ref{lem:hom-green-operator} and \ref{lem:hom-forcing-estimates}
give \(W_n=\mathcal G\mathcal F_n\in X\) inductively, starting with
\(\mathcal F_1=(bW_0)'\). For a common constant \(C\) independent
of \(n\), they give \(\|W_1\|_X\leq C\) and
\[
 \begin{aligned}
 \|W_n\|_X
 &\leq \|\mathcal G\|_{Y\to X}\|\mathcal F_n\|_Y\\
 &\leq C\left(\|W_{n-1}\|_X
    +\sum_{j=1}^{n-1}\|W_j\|_X\|W_{n-j}\|_X\right),
 \qquad n\geq2.
 \end{aligned}
\]
Apply Lemma~\ref{lem:hom-scalar-majorant} to \(a_n=\|W_n\|_X\).
For sufficiently small \(t=|\varepsilon_{\mathrm a}|\),
\[
 \sum_{n\geq1}t^n\|W_n\|_X\leq m(t),\qquad
 \sum_{n\geq1}t^n\|\mathcal F_n\|_Y\leq C\bigl(t+tm(t)+m(t)^2\bigr).
\]
Let \(h=\sum_{n\geq1}\varepsilon_{\mathrm a}^nW_n\). This series is
absolutely convergent in \(X\) and defines an analytic function near
\(\varepsilon_{\mathrm a}=0\). The forcing estimates in
Lemma~\ref{lem:hom-forcing-estimates} allow us to evaluate
the drift sum and the Cauchy product in \(Y\):
\[
 \begin{aligned}
 \sum_{n\geq1}\varepsilon_{\mathrm a}^n(bW_{n-1})'
   &=\varepsilon_{\mathrm a}\bigl(b(W_0+h)\bigr)',\\
 \sum_{n\geq2}\varepsilon_{\mathrm a}^n
 \sum_{j=1}^{n-1}W_jW_{n-j}&=h^2.
 \end{aligned}
\]
By the bound \eqref{eq:hom-green-bound}, summing
\(W_n=\mathcal G\mathcal F_n\) gives
\[
 h=\mathcal G\left[\sum_{n\geq1}\varepsilon_{\mathrm a}^n\mathcal F_n\right]
 =\mathcal G\left[\varepsilon_{\mathrm a}(b(W_0+h))'+gh^2\right].
\]
For \(N=W_0+h\), expanding \(gN(1-N)\) and cancelling the
zero-aerotaxis equation for \(W_0\) rewrites the differential equation
in \eqref{eq:hom-wave-equation} as
\[
 \mathcal Lh=\varepsilon_{\mathrm a}\bigl(b(W_0+h)\bigr)'+gh^2.
\]
Applying \(\mathcal L\mathcal G f=f\) from
Lemma~\ref{lem:hom-green-operator} to the fixed-point equation shows
that the sum \(h\) satisfies this equation almost everywhere. Since
\(h\in X\), it vanishes at both ends and at \(\zeta_\phi\), so \(W_0+h\)
retains the end states and the fixed level of \(W_0\).

Conversely, let \(W_0+\widetilde h\in W_0+X\) solve the wave equation
in the sense of distributions. Its correction \(\widetilde h\)
satisfies the same equation, whose right-hand side belongs to \(Y\)
by Lemma~\ref{lem:hom-forcing-estimates}. This right-hand side is
locally bounded, as are the terms involving \(\widetilde h\) and
\(\widetilde h'\). Hence the distributional second derivative
\(\widetilde h''\) is locally bounded and \(\widetilde h'\) is locally
absolutely continuous. Lemma~\ref{lem:hom-green-operator} then gives
\(\mathcal G\mathcal L\widetilde h=\widetilde h\), which puts
\(\widetilde h\) in the same fixed-point equation.

To prove local uniqueness, subtract the fixed-point equations for
two corrections \(h,\widetilde h\in X\) and use
\(h^2-\widetilde h^2=(h+\widetilde h)(h-\widetilde h)\) to obtain
\[
 \|h-\widetilde h\|_X
 \leq C\bigl(|\varepsilon_{\mathrm a}|+\|h\|_X+\|\widetilde h\|_X\bigr)
 \|h-\widetilde h\|_X.
\]
For sufficiently small \(|\varepsilon_{\mathrm a}|\), the factor on the
right is less than one in a neighbourhood of \(h=0\) in \(X\). Thus any
two solutions in that neighbourhood coincide.

\smallskip
\noindent\emph{Strict monotonicity.}
Although \(W_0'\) tends to zero in both tails, dividing by the weight
in \eqref{eq:hom-convergence-norm} gives a positive lower bound for
the magnitude of the baseline slope. Indeed, by
\eqref{eq:hom-leading-derivative},
\[
 \frac{-W_0'(\zeta)}{\psi_X(\zeta)}=
 \begin{cases}
 2\omega_F C_\phi/(1+C_\phi e^{\omega_F\zeta})^3,&\zeta\leq0,\\
 2\omega_F C_\phi/(C_\phi+e^{-\omega_F\zeta})^3,&\zeta>0
 \end{cases}
 \quad\geq |W_0'(0)|>0.
\]
Since \(h=\sum_{n\geq1}\varepsilon_{\mathrm a}^nW_n\) and
\(\|W_n\|_X\leq m_n\), the triangle inequality gives
\[
 \|h\|_X
 \leq \sum_{n\geq1}t^n\|W_n\|_X
 \leq \sum_{n\geq1}m_nt^n=m(t),\qquad t=|\varepsilon_{\mathrm a}|.
\]
Using \(|h'(\zeta)|\leq\psi_X(\zeta)\|h\|_X\), we obtain
\[
 W_0'(\zeta)+h'(\zeta)
 \leq -\psi_X(\zeta)\bigl(|W_0'(0)|-m(|\varepsilon_{\mathrm a}|)\bigr).
\]
Since \(m(t)\to0\) as \(t\to0\), the bracket is positive for
sufficiently small real \(\varepsilon_{\mathrm a}\). Hence
\(N_{\varepsilon_{\mathrm a}}'<0\) on the whole line.
\end{proof}

\smallskip
\noindent\emph{Extension to other fixed speeds.}
The scalar majorant does not depend on the form of \(W_0\), so only
the Green and forcing estimates need to be adapted.
For a fixed \(c>2\sqrt{D_Ng}\), let
\(\mu=(\sqrt{c^2+4D_Ng}-c)/(2D_N)\) and let \(\kappa_-<\kappa_+\) be
the positive roots of \(D_N\kappa^2-c\kappa+g=0\), so that
\(\kappa_-+\kappa_+=c/D_N\). Here \(W_0\) is the Fisher--KPP front at
this speed, normalized by \(W_0(\zeta_\phi)=N_\phi\).
The profile bounds \citep[Lemma~2.2]{alfaro2011sharp} give, for some
constant \(C\geq1\) independent of \(\zeta\),
\[
 \begin{aligned}
 C^{-1}e^{\mu\zeta}
 &\leq 1-W_0(\zeta) \leq Ce^{\mu\zeta}, &&\zeta\leq0,\\
 C^{-1}e^{-\kappa_-\zeta}
 &\leq W_0(\zeta) \leq Ce^{-\kappa_-\zeta}, &&\zeta\geq0.
 \end{aligned}
\]
To obtain bounds for the slope itself, integrate the Fisher--KPP
equation with factor \(e^{c\zeta/D_N}\):
\[
 -W_0'(\zeta)=\frac{g}{D_N}e^{-c\zeta/D_N}
 \int_{-\infty}^{\zeta}e^{c\eta/D_N}
 W_0(\eta)\bigl(1-W_0(\eta)\bigr)\,\mathrm d\eta .
\]
The left boundary term vanishes by the derivative bound in the same
lemma. Since \(W_0\) is bounded away from zero on the left and
\(1-W_0\) is bounded away from zero on the right, the integrand is
bounded on both sides by positive multiples of
\(e^{(c/D_N+\mu)\eta}\) for \(\eta\leq0\) and \(e^{\kappa_+\eta}\)
for \(\eta\geq0\). Integrating these bounds, splitting the integral
at zero when \(\zeta>0\), yields
\[
 \begin{aligned}
 C^{-1}e^{\mu\zeta}
 &\leq -W_0'(\zeta) \leq Ce^{\mu\zeta}, &&\zeta\leq0,\\
 C^{-1}e^{-\kappa_-\zeta}
 &\leq -W_0'(\zeta) \leq Ce^{-\kappa_-\zeta}, &&\zeta\geq0,
 \end{aligned}
\]
with \(C\) enlarged if needed. The wave equation gives the same upper
decay bounds for \(|W_0''|\).
If \(\lambda_{\rm ox}^{-1}>\mu\), use
\(e^{\mu\zeta}\) and \(e^{-\kappa_-\zeta}\) as the two weights in \(X\).
For \(Y\), require left and right decay at rates \(\mu+\delta\) and
\(\kappa_-+\delta\), respectively, with
\[
 0<\delta<
 \min\{\lambda_{\rm ox}^{-1}-\mu,\mu,\kappa_-,\kappa_+-\kappa_-\}.
\]
The pointwise estimates in Lemma~\ref{lem:hom-forcing-estimates}
then give the same bounds in the adapted \(Y\), since
\[
 \begin{aligned}
 \mu+\delta &< \min\{\lambda_{\rm ox}^{-1},2\mu\},\\
 \kappa_-+\delta &< \min\{\lambda_{\rm ox}^{-1}+\kappa_-,2\kappa_-\}.
 \end{aligned}
\]

For the Green estimate, the first integration still starts at
\(-\infty\) because its boundary term is
\(O(e^{(c/D_N+2\mu)\zeta})\) there. Applying
\eqref{eq:hom-once-integrated-recursion} on the two half-lines gives
\[
 \begin{aligned}
 \left|\left(\frac{h}{W_0'}\right)'(\zeta)\right|
 &\leq C\|f\|_Y e^{-(c/D_N+2\mu)\zeta}
 \int_{-\infty}^{\zeta} e^{(c/D_N+2\mu+\delta)\eta}\,\mathrm d\eta
 \leq C\|f\|_Y e^{\delta\zeta}, &&\zeta\leq0,\\
 \left|\left(\frac{h}{W_0'}\right)'(\zeta)\right|
 &\leq C\|f\|_Y e^{-(\kappa_+-\kappa_-)\zeta}
 \left(1+\int_0^\zeta e^{(\kappa_+-\kappa_--\delta)\eta}\,\mathrm d\eta\right)
 \leq C\|f\|_Y e^{-\delta\zeta}, &&\zeta>0.
 \end{aligned}
\]
The quotient derivative is again bounded and integrable, so the
second integration and the product rule give
\eqref{eq:hom-green-bound}. Thus Lemmas~\ref{lem:hom-green-operator}
and \ref{lem:hom-forcing-estimates} hold in the adapted spaces, so the
convergence and local uniqueness argument applies at this fixed speed.
For strict monotonicity, the lower bounds on \(-W_0'\) give
\[
 \inf_{\zeta\in\mathbb R}\frac{-W_0'(\zeta)}{\psi_X(\zeta)}>0
\]
for the adapted weight \(\psi_X\). The same slope comparison then
gives \(N_{\varepsilon_{\mathrm a}}'<0\) for sufficiently small real
\(\varepsilon_{\mathrm a}\). The repeated-root case \(c=2\sqrt{D_Ng}\)
is not covered by these estimates.

\subsection{Numerical computation of the travelling waves}
\label{app:wave-flux-formulation}

For numerical iteration it is preferable not to differentiate the piecewise
coefficient \(b\).  Define the exact moving-frame flux
\begin{equation}
 J_{\varepsilon_{\mathrm a}}
 :=D_NN_{\varepsilon_{\mathrm a}}'
   +(c-\varepsilon_{\mathrm a}b)N_{\varepsilon_{\mathrm a}}.
 \label{eq:hom-exact-flux}
\end{equation}
Equation \eqref{eq:hom-wave-equation} is equivalent to
\begin{equation}
 N_{\varepsilon_{\mathrm a}}'
 =\frac{J_{\varepsilon_{\mathrm a}}
 -(c-\varepsilon_{\mathrm a}b)N_{\varepsilon_{\mathrm a}}}{D_N},
 \qquad
 J_{\varepsilon_{\mathrm a}}'
 =-gN_{\varepsilon_{\mathrm a}}(1-N_{\varepsilon_{\mathrm a}}).
 \label{eq:hom-flux-system}
\end{equation}
Writing
\(J_{\varepsilon_{\mathrm a}}
=\sum_{n\geq0}\varepsilon_{\mathrm a}^{n}J_n\) gives
\begin{equation}
 J_0=D_NW_0'+cW_0,
 \qquad
 J_n=D_NW_n'+cW_n-bW_{n-1},
 \quad n\geq1,
 \label{eq:hom-flux-coefficients}
\end{equation}
and hence the equivalent first-order recursion
\begin{subequations}
\label{eq:hom-first-order-recursion}
\begin{align}
 W_n'&=\frac{J_n-cW_n+bW_{n-1}}{D_N},\\
 J_n'&=-g(1-2W_0)W_n
       +g\sum_{j=1}^{n-1}W_jW_{n-j}.
\end{align}
\end{subequations}

For the comparison in Section~\ref{subsec:hom-numerical-validation}, the
first-order systems \eqref{eq:hom-flux-system} and
\eqref{eq:hom-first-order-recursion} are integrated on
\([-56,35]\) by the classical fourth-order Runge--Kutta method with step
\(2\times10^{-3}\).  For the nonlinear wave, the amplitude of the admissible
left far-field mode is adjusted until the phase condition
\eqref{eq:hom-phase-condition} is satisfied.  For each correction \(W_n\), \(n\geq1\), the phase
condition is imposed in the form \(W_n(\zeta_\phi)=0\).  At the finite left
endpoint \(\zeta_{\min}=-56\), the decaying-mode asymptotics are implemented
as
\begin{equation}
 N_{\rm num}'(\zeta_{\min};\varepsilon_{\mathrm a})
 =\omega_F\bigl[N_{\rm num}(\zeta_{\min};\varepsilon_{\mathrm a})-1\bigr],
 \qquad
 W_n'(\zeta_{\min})=\omega_FW_n(\zeta_{\min}).
 \label{eq:hom-left-numerical-asymptotics}
\end{equation}
At \(\zeta_{\max}=35\), we check the computed tail for
decay towards the right equilibrium, whose two linearized modes decay.
No additional shooting condition is imposed at that endpoint.
At the largest strength, \(\varepsilon_{\mathrm a}=1.10\),
continuing to \(\zeta=70\) gives \(N_{\rm num}\simeq3.5\times10^{-5}\)
and a logarithmic decay rate \(-N_{\rm num}'/N_{\rm num}\simeq0.1815\),
close to the slow Fisher--KPP rate \(2\omega_F\simeq0.1826\).

At \(\varepsilon_{\mathrm a}=1\), reducing the reference-wave step from
\(0.002\) to \(0.001\) changes the density by at most
\(3.2\times10^{-13}\) on \([-56,35]\).  Reducing the step used for
the coefficient equations from \(0.004\) to \(0.002\) changes the
eighth-order profile by at most \(2.0\times10^{-6}\) on the same
interval. Both changes are small compared with the
discrepancy between the reconstructed and nonlinear profiles at this
strength.

\subsection{Additional reconstruction results}
\label{app:wave-additional-results}
This subsection records the strength comparisons supporting
Section~\ref{subsec:hom-numerical-validation}. All profiles use
\eqref{eq:hom-validation-parameters}, with the same wave speed and
density-level condition throughout. At \(\varepsilon_{\mathrm a}=1\),
the directly computed trough and peak are
\begin{equation}
 (\zeta_{\rm tr},N_{\rm tr})=(-2.54430,0.48164),
 \qquad
 (\zeta_{\rm pk},N_{\rm pk})=(1.16606,1.21631).
 \label{eq:hom-numerical-extrema}
\end{equation}
The difference in their density values is \(0.734671\).

\begin{figure}[htbp]
 \centering
 \includegraphics[width=\textwidth]
 {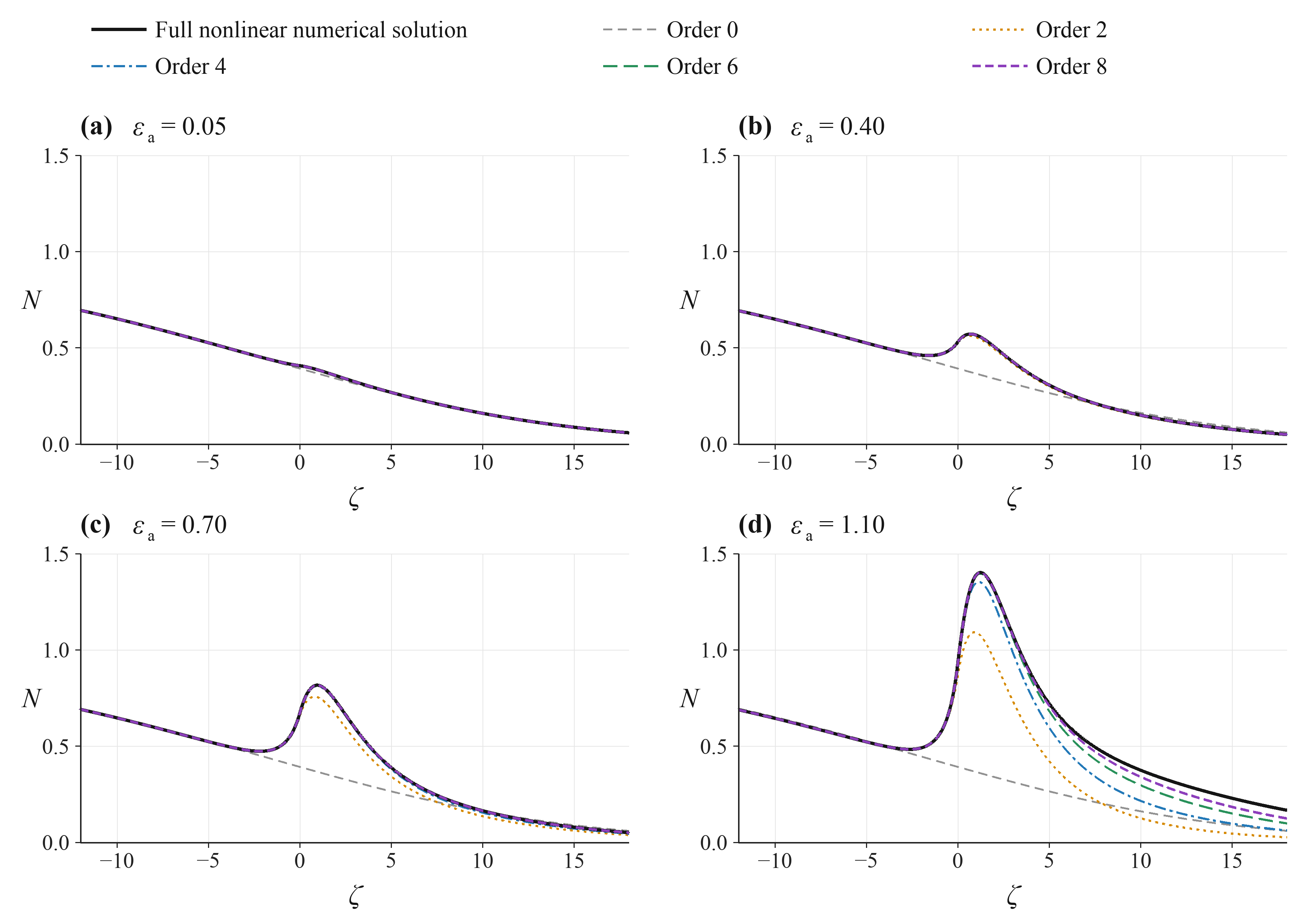}
 \caption{Truncated density profiles \(N^{[m]}\), \(m=0,2,4,6,8\),
 compared with the full nonlinear numerical solution \(N_{\rm num}\)
 (black) at (a) \(\varepsilon_{\mathrm a}=0.05\),
 (b) \(0.40\), (c) \(0.70\), and (d) \(1.10\).
 All other parameters are fixed as in
 \eqref{eq:hom-validation-parameters}.
 The displayed interval \(-12\leq\zeta\leq18\) focuses on the density
 profiles near the oxygen transition; the complete wave at
 \(\varepsilon_{\mathrm a}=1\) is shown in
 Figure~\ref{fig:global-homotopy-comparison}(a).}
 \label{fig:hom-strength-orders}
\end{figure}

Using the same coefficient profiles \(W_n\), we compare reconstructions
with independently computed nonlinear waves at
\(\varepsilon_{\mathrm a}=0,0.05,0.10,\ldots,1.00,1.05,1.10\).
Figure~\ref{fig:hom-strength-orders} shows four representative strengths.
The nonlinear wave is monotone at \(0.05\); the three larger displayed
strengths have trough--peak profiles. At the lower strengths, the
higher-order reconstructions nearly coincide. Their improvement is
clearest at \(1.10\), where a visible right-tail discrepancy remains
at order eight.

Table~\ref{tab:hom-epsilon-scan} compares the
eighth-order reconstructions with the computed nonlinear waves on
\(\Omega_{\rm cmp}=[-8,12]\) using
\eqref{eq:hom-max-error}--\eqref{eq:hom-relative-error}. The smallest
differences may also reflect numerical error in the two profiles.
The relative \(L^2\) error is below one percent at every sampled strength
up to one and approximately \(2.4\%\) at \(1.10\).
Unit strength denotes the target problem, with finite-order accuracy
assessed numerically on both sides of that value.

\begin{table}[htbp]
 \centering
 \caption{Errors of the eighth-order approximation at selected
 aerotactic strengths, measured on \(\Omega_{\rm cmp}=[-8,12]\).
 All rows use the coefficient profiles obtained in
 Section~\ref{subsec:hom-recursion}.}
 \label{tab:hom-epsilon-scan}
\begin{tabular}{@{}rrr@{}}
 \toprule
 \(\varepsilon_{\mathrm a}\) & \(E_\infty^{[8]}(\varepsilon_{\mathrm a})\)
 & \(E_2^{[8]}(\varepsilon_{\mathrm a})\) \\
 \midrule
 0.10 & \(1.4062\times10^{-8}\) & \(1.3587\times10^{-8}\) \\
 0.40 & \(1.8263\times10^{-6}\) & \(2.1186\times10^{-6}\) \\
 0.70 & \(3.7996\times10^{-4}\) & \(3.6412\times10^{-4}\) \\
 1.00 & \(1.4419\times10^{-2}\) & \(9.8426\times10^{-3}\) \\
 1.05 & \(2.4494\times10^{-2}\) & \(1.5471\times10^{-2}\) \\
 1.10 & \(4.1101\times10^{-2}\) & \(2.3822\times10^{-2}\) \\
 \bottomrule
 \end{tabular}
\end{table}

\FloatBarrier

\subsection{Local onset of the trough--peak profile}
\label{app:wave-onset}

The step source leaves \(u'\) and \(b\) continuous at \(\zeta=0\), but
\(b'\) has a jump.  For a function \(f\), write
\([f]_0:=f(0^+)-f(0^-)\).  In particular,
\begin{equation}
 [b']_0:=b'(0^+)-b'(0^-)
 =-\frac{\chi_{\rm a}U_0}{\lambda_{\rm ox}^2}.
 \label{eq:hom-drift-jump}
\end{equation}
Therefore
\begin{equation}
 [W_n]_0=[W_n']_0=0,
 \qquad
 D_N[W_n'']_0=[b']_0W_{n-1}(0),
 \qquad n\geq1.
 \label{eq:hom-coefficient-jump}
\end{equation}
The full density is \(C^1\), but its second derivative generally has a finite
jump:
\begin{equation}
 D_N[N_{\varepsilon_{\mathrm a}}'']_0
 =-\varepsilon_{\mathrm a}
   \frac{\chi_{\rm a}U_0}{\lambda_{\rm ox}^2}
   N_{\varepsilon_{\mathrm a}}(0).
 \label{eq:hom-full-jump}
\end{equation}
We next describe the onset of the trough--peak structure along the
computed branch of Section~\ref{subsec:hom-numerical-validation}.
Define, on a fixed interval containing the oxygen layer,
\begin{equation}
 M(\varepsilon_{\mathrm a})
 :=\max_{\zeta\in I_c}N_{\varepsilon_{\mathrm a}}'(\zeta),
 \qquad I_c=[-3.5,3.5],
 \qquad
 \varepsilon_{\mathrm a,c}
 :=\inf\bigl\{\varepsilon_{\mathrm a}\in[0,1]:
 M(\varepsilon_{\mathrm a})\geq0\bigr\}.
 \label{eq:hom-critical-parameter}
\end{equation}
Along the computed branch,
\(N_{\varepsilon_{\mathrm a}}'(-3.5)<0\) and
\(N_{\varepsilon_{\mathrm a}}'(3.5)<0\); hence a positive value of \(M\)
corresponds to an interior trough--peak pair rather than to an endpoint
effect. In the numerical scan, the first zero of the
slope in \(I_c\) occurs at the interface. Bisection of the interface
condition \(N_{\varepsilon_{\mathrm a}}'(0)=0\) gives
\(\varepsilon_{\mathrm a,c}\simeq0.08981\).
This value corresponds to
\eqref{eq:hom-validation-parameters} and is unchanged to the reported
precision when the left shooting endpoint is moved from \(-56\) to
\(-96\). At this contact, the
one-sided curvatures have opposite signs:
\begin{equation}
 N_{\varepsilon_{\mathrm a,c}}'(0)=0,
 \qquad
 \gamma_-:=N_{\varepsilon_{\mathrm a,c}}''(0^-)>0,
 \qquad
 \gamma_+:=N_{\varepsilon_{\mathrm a,c}}''(0^+)<0.
 \label{eq:hom-critical-cusp}
\end{equation}
Let
\[
 \Delta\varepsilon
 :=\varepsilon_{\mathrm a}-\varepsilon_{\mathrm a,c},
 \qquad
 \alpha_c:=
 \left.\partial_{\varepsilon_{\mathrm a}}
 N_{\varepsilon_{\mathrm a}}'(0)
 \right|_{\varepsilon_{\mathrm a}=\varepsilon_{\mathrm a,c}}>0.
\]
We compute \(\alpha_c\) by differentiating
\eqref{eq:hom-flux-system} with respect to \(\varepsilon_{\mathrm a}\)
and imposing \(\partial_{\varepsilon_{\mathrm a}}
N_{\varepsilon_{\mathrm a}}(\zeta_\phi)=0\) at the fixed density level.
The computed coefficients are \(\alpha_c\simeq0.32208\),
\(\gamma_-\simeq0.02735\), and \(\gamma_+\simeq-0.05169\),
confirming the indicated signs and non-degeneracy.
To see how the positive-slope region opens beyond
contact, we expand the slope separately on the two sides. If it is
jointly \(C^2\) in \((\zeta,\varepsilon_{\mathrm a})\) up to the
interface from each side, then
\eqref{eq:hom-one-sided-slope-expansion} holds:
\begin{equation}
 N_{\varepsilon_{\mathrm a}}'(\zeta)
 =
 \begin{cases}
  \alpha_c\Delta\varepsilon+\gamma_-\zeta,
     &\zeta<0,\\
  \alpha_c\Delta\varepsilon+\gamma_+\zeta,
     &\zeta>0,
 \end{cases}
 +O\!\left(\bigl(\Delta\varepsilon\bigr)^2
 +|\Delta\varepsilon\,\zeta|+\zeta^2\right).
 \label{eq:hom-one-sided-slope-expansion}
\end{equation}
For \(\Delta\varepsilon>0\), let \(\zeta_{\rm tr}<0<\zeta_{\rm pk}\)
denote the two roots of \(N_{\varepsilon_{\mathrm a}}'=0\) nearest the
origin, selected by
\[
 N_{\varepsilon_{\mathrm a}}''(\zeta_{\rm tr})>0,
 \qquad
 N_{\varepsilon_{\mathrm a}}''(\zeta_{\rm pk})<0.
\]
Equation \eqref{eq:hom-one-sided-slope-expansion} gives
\begin{equation}
 \begin{aligned}
 \zeta_{\rm tr}
 &=-\frac{\alpha_c}{\gamma_-}\Delta\varepsilon
   +O\!\left(\bigl(\Delta\varepsilon\bigr)^2\right),\\
 \zeta_{\rm pk}
 &=-\frac{\alpha_c}{\gamma_+}\Delta\varepsilon
   +O\!\left(\bigl(\Delta\varepsilon\bigr)^2\right).
 \end{aligned}
 \label{eq:hom-extrema-locations}
\end{equation}
We denote the corresponding density values by
\begin{equation}
 N_{\rm tr}(\varepsilon_{\mathrm a})
 :=N_{\varepsilon_{\mathrm a}}(\zeta_{\rm tr}),
 \qquad
 N_{\rm pk}(\varepsilon_{\mathrm a})
 :=N_{\varepsilon_{\mathrm a}}(\zeta_{\rm pk}).
 \label{eq:hom-extrema-values}
\end{equation}
Moreover,
\begin{equation}
 \begin{aligned}
 N_{\varepsilon_{\mathrm a}}(\zeta_{\rm pk})
 -N_{\varepsilon_{\mathrm a}}(\zeta_{\rm tr})
 ={}&\frac{\alpha_c^2}{2}
 \left(\frac{1}{\gamma_-}-\frac{1}{\gamma_+}\right)
 \bigl(\Delta\varepsilon\bigr)^2
 +O\!\left(\bigl(\Delta\varepsilon\bigr)^3\right).
 \end{aligned}
 \label{eq:hom-peak-trough-scaling}
\end{equation}
The linear separation and quadratic amplitude reflect
the cusp in the density slope at first contact. This cusp comes from
the jump in \(b'\) at the step source, so a smooth oxygen supply
requires a separate onset analysis, even when the same whole-line
recursion applies under its decay assumptions.
\end{appendices}

\bibliography{ref}
\end{document}